\documentclass{amsart}
\usepackage{stmaryrd}
\usepackage{graphicx}
\usepackage{bxtexlogo}
\usepackage{amsmath, amssymb}
\usepackage{amsthm}
\usepackage{type1cm}
\usepackage{enumitem}
\usepackage{ascmac}
\usepackage{bm}
\usepackage{time}
\usepackage{here}
\usepackage{mathrsfs}
\usepackage[all]{xy}
\usepackage{tikz}

\title[involution]{Involutions on Felder's filtration of the Kashiwara--Vergne Lie algebra}
\author{Kota Baba}
\address{Graduate School of Mathematics, Nagoya University, Chikusa-ku, Furo-cho, Nagoya, 464-8602,  Japan}
\email{baba.kota.d6@s.mail.nagoya-u.ac.jp}
\date{\today}

\DeclareFontFamily{U}{wncy}{}
\DeclareFontShape{U}{wncy}{m}{n}{<->wncyr10}{}
\DeclareSymbolFont{cyrillic}{U}{wncy}{m}{n}
\DeclareMathSymbol{\shafont}{\mathbin}{cyrillic}{"58} 

\usetikzlibrary{decorations.markings,arrows,calc}
\usetikzlibrary{arrows.meta}

\theoremstyle{definition}
\newtheorem{thm}{Theorem}[section]
\newtheorem*{thm*}{Theorem}

\theoremstyle{definition}
\newtheorem{dfn}[thm]{Definition}
\newtheorem*{dfn*}{Definition}
\newtheorem{ex}[thm]{Example}
\newtheorem{prop}[thm]{Proposition}
\newtheorem{lem}[thm]{Lemma}
\newtheorem{cor}[thm]{Corollary}
\newtheorem{rem}[thm]{Remark}

\numberwithin{equation}{section}

\newcommand{\KK}{\mathbb{K}}

\newcommand{\ZZ}{\mathbb{Z}}

\newcommand{\QQ}{\mathbb{Q}}
\newcommand{\RR}{\mathbb{R}}

\newcommand{\tr}{\mathrm{Tr}~}

\newcommand{\sgn}{\mathrm{sgn}}

\newcommand{\id}{\mathrm{id}}

\newcommand{\krv}{\mathfrak{krv}}
\newcommand{\krvt}{\widehat{\mathfrak{krv}_2}}
\newcommand{\krvtk}{{\widehat{\mathfrak{krv}}_2^{k}}}
\newcommand{\krvn}{\mathfrak{krv}_n}
\newcommand{\krvnk}{{\mathfrak{krv}}_n^{k}}
\newcommand{\sder}{\mathfrak{sder}}
\newcommand{\sdern}{\mathfrak{sder}_n}
\newcommand{\tder}{\mathfrak{tder}}
\newcommand{\tra}{\mathfrak{tr}}
\newcommand{\gr}{{\mathrm{gr}}}
\newcommand{\ICG}{\mathrm{ICG}}
\newcommand{\triv}{\mathsf{triv}}
\newcommand{\gra}{\mathsf{gra}}
\newcommand{\hatgra}{\widehat{\mathsf{gra}}}
\newcommand{\hattriv}{\widehat{\mathsf{triv}}}
\newcommand{\lie}{\mathfrak{lie}}
\newcommand{\wt}{\mathrm{wt}}
\newcommand{\li}{L_{\infty}}
\newcommand{\val}{{\mathrm{val}}}
\newcommand{\divg}{{\mathrm{div}}}
\newcommand{\wvmn}{\bigwedge V_{m,n}}
\newcommand{\loopL}{\mathrm{L}}
\newcommand{\wT}{\widehat\Theta}
\newcommand{\hatIt}{\widehat{\mathrm{It}}}
\tikzset{
	pics/torus/.style n args={3}{
		code = {
			\providecolor{pgffillcolor}{rgb}{1,1,1}
			\begin{scope}[
				yscale=cos(#3),
				outer torus/.style = {draw,line width/.expanded={\the\dimexpr2\pgflinewidth+#2*2},line join=round},
				inner torus/.style = {draw=pgffillcolor,line width={#2*2}}
				]
				\draw[outer torus] circle(#1);\draw[inner torus] circle(#1);
				\draw[outer torus] (180:#1) arc (180:360:#1);\draw[inner torus,line cap=round] (180:#1) arc (180:360:#1);
			\end{scope}
		}
	}
}

\begin{document}
\maketitle
        \begin{abstract}
     We study involutions on descending filtrations constructed by M. Felder associated with the Kashiwara--Vergne Lie algebras.
For each integer $n\ge2$, the Kashiwara--Vergne Lie algebra is realized as a Lie subalgebra of the special derivations of the free Lie algebra on $n$ generators.
It admits an involution corresponding to the transposition exchanging $1$ and $n+1$.
We prove that this involution also preserves the Lie subalgebras in Felder's filtration associated with the Kashiwara--Vergne Lie algebra.
The proof lifts this involution to a chain involution on the graph complex that preserves the filtration by internal loop number.
        \end{abstract}
        \tableofcontents
        \section{Introduction}
The Kashiwara--Vergne Lie algebra plays an important role in the study of the relationship between the Kashiwara--Vergne problem and Drinfeld associators by Alekseev--Torossian~\cite{AT}.
In this paper, we focus on the descending filtration on the Kashiwara--Vergne Lie algebra constructed by M. Felder~\cite{Fe} using graph complexes.
In particular, we show that each Lie subalgebra in Felder's filtration is stable under the involution on the Kashiwara--Vergne Lie algebra mentioned in \cite{EF} and \cite{Re}.

In \cite{AT}, for $n\ge 2$, the Kashiwara--Vergne Lie algebra $\krvn$ is defined as a Lie subalgebra of $\sder_n$, the Lie algebra of special derivations of the completed free Lie algebra $\lie_n$ generated by $x_1,\dots,x_n$.
For $n=2$, weakening the divergence condition yields the extended Kashiwara--Vergne Lie algebra $\krvt$, with $\krv_2\subset\krvt$.
These Lie algebras carry symmetric group actions induced by permutations of the variables.

Furthermore, setting $x_{n+1}:=-x_1-\cdots-x_n$, we can define an involution $\theta$ on $\sder_n$ corresponding to the exchange of $x_1$ and $x_{n+1}$.
Together with the $\mathfrak{S}_n$-action, this involution yields an
$\mathfrak{S}_{n+1}$-action on the Lie subalgebra $\sder_n^{\geq 2}$ consisting
of elements of weight at least $2$. Here, $\mathfrak{S}_n$ denotes the symmetric
group on $n$ letters.
This action preserves $\krvn^{\geq2}$ and, when $n=2$, also preserves $(\krvt)^{\geq2}$.

On the other hand, \v{S}evera--Willwacher~\cite{sw} described the Kashiwara--Vergne Lie algebra using the complex $\ICG(n)$ of internally connected graphs.
Using this description, Felder~\cite{Fe} constructed descending sequences of Lie subalgebras of Kashiwara--Vergne Lie algebra by imposing the conditions in the graph complexes up to successively higher internal loop numbers.

We denote the descending sequences considered in this paper by
$\{\krvnk\}_{k\ge1}$ and $\{\krvtk\}_{k\ge1}$.
Each $\krvnk$ is a Lie subalgebra of $\krvn$, and each $\krvtk$ is a Lie subalgebra of  $\krvt$.
They are stable under permutations of the variables, as follows from their definitions in terms of graph complexes.
The main purpose of this paper is to prove that the additional involution $\theta$ also preserves each Lie subalgebra in Felder's filtration.

\begin{thm}\label{thm:main}
\emph{For every $k\ge1$, the following statements hold.}
\begin{itemize}
  \item[(1)] \emph{For every $n\ge2$, $\krvnk$ is stable under the involution $\theta$ on $\sder_n$.
  Namely,
  \[
    \theta(\krvnk)=\krvnk.
  \]}

  \item[(2)] \emph{$\krvtk$ is stable under the involution $\theta$ on $\sder_2$.
  Namely,
  \[
    \theta(\krvtk)=\krvtk.
  \]}
\end{itemize}
\end{thm}

It follows that, for every $k\ge1$,
$(\krv_n^k)^{\geq2}$ is stable under the $\mathfrak{S}_{n+1}$-action on $\sder_n^{\geq2}$,
and $(\krvtk)^{\geq2}$ is stable under the $S_3$-action on $\sder_2^{\geq2}$.

The key to the proof is a construction realizing the involution $\theta$ on the graph complex.
The map corresponds to $\theta$ on the associated graded complex, but does not in general commute with the differential of $\ICG(n)$.
By adding terms that increase the internal loop number, we construct an involution $\Theta$ that preserves the filtration by internal loop number and commutes with the differential.
The map induced by this involution on the associated graded complex coincides with $\theta$.
This proves Theorem~\ref{thm:main}$(1)$.
To prove $(2)$, we further examine the relationship between $\Theta$ and the cosimplicial differential $\delta$ and show that the condition defining $\krvtk$ is preserved.

\medskip
{\bf Structure of this paper}.
The paper is organized as follows. Section~2 reviews the Kashiwara--Vergne Lie algebras and the symmetric group actions.
In Section~3, we review the definition of Felder's descending filtration on the Kashiwara--Vergne Lie algebra.
We also review the definitions of the graph complexes needed for this construction and the relationship between special derivations and graph complexes.
A more detailed account of this relationship is given in Appendix~\ref{appendix:The spectral sequence and special derivations}.
Section~4 gives an algebraic description of graphs and vertex splitting using exterior algebras.
Section~5 discusses symmetric group actions and the involution $\theta$ on graph complexes.
Section~6 proves Theorem~\ref{thm:main}. 
      \section{Kashiwara--Vergne Lie algebra and symmetric group action}\label{section:kvlieintro}
In this section, we recall briefly the definition of the Kashiwara--Vergne Lie algebra and its basic properties, including symmetric group actions. For details on the definition of the Kashiwara--Vergne Lie algebra, see \cite{AT}.

Throughout, let $\KK$ be a field of characteristic $0$. Let $\lie_n$ be the completed free Lie algebra generated by $x_1,\dots,x_n$, where the completion is taken with respect to the weight grading in which each generator has weight $1$.
We regard $\lie_n$ as a Lie subalgebra of the completed free associative algebra
$A_n:=\KK\langle\!\langle x_1,\dots,x_n\rangle\!\rangle$
equipped with the commutator bracket $[a,b]=ab-ba$.

Let $A_n^+$ be the closed subspace of $A_n$ consisting of elements with zero constant term.
Define the space of cyclic words in $x_1,\dots,x_n$ by
\[
  \tra_n
  := A_n^+\big/
     \,\,\overline{\operatorname{span}_{\KK}\{[a,b]\mid a,b\in A_n\}}
\]
and denote the quotient map by $\tr\colon A_n^+\to\tra_n$.
The overline denotes closure in the weight topology.
The weight-$m$ component of $\tra_n$ has a basis indexed by equivalence classes of words of length $m$ under cyclic permutation.
A continuous derivation $u$ of $\lie_n$ is called a \emph{tangential derivation} if
there exist $a_1,\dots,a_n\in\lie_n$ such that
\[
  u(x_i)=[x_i,a_i]\qquad (1\leq i\leq n)
\]
holds. We denote the Lie algebra of all tangential derivations by $\tder_n$.
Since the centralizer of $x_i$ in $\lie_n$ is $\KK x_i$,
the elements $a_1,\dots,a_n$ are uniquely determined by requiring
the coefficient of $x_i$ in the weight-$1$ component of each $a_i$ to be $0$.
We call the resulting tuple $(a_1,\dots,a_n)$ the \emph{normalized representation} of $u$.
Throughout, we write $u=(a_1,\dots,a_n)$ under this convention.
A tangential derivation that satisfies $u(x_1+\cdots+x_n)=0$ is called a
\emph{special derivation}, and we denote the Lie subalgebra of all such derivations by
\[
  \sdern:=\{u\in\tder_n\mid u(x_1+\cdots+x_n)=0\}.
\]
In \cite{AT}, for $n\ge2$, the Kashiwara--Vergne Lie algebra was defined as a Lie subalgebra of $\sder_n$ as follows.
\begin{dfn}[\cite{AT}]
  For $n\ge2$,  we define the \emph{Kashiwara--Vergne Lie algebra} $\krvn$ by
  \[
    \krvn:=\{u\in\sdern\mid\divg(u)=0\}.
\]
  For $n=2$, we also define the Lie subalgebra
  $\krvt$ of $\sder_2$ containing $\krv_2$ by
  \[
    \krvt:=\{u\in\sder_2\mid\divg(u)\in\delta(\tra_1)\}
  \]
  and call it the \emph{extended Kashiwara--Vergne Lie algebra}.
\end{dfn}
 For each $n\geq 2$, these are Lie subalgebras of $\sder_n$\,(see\,\cite{AT}).
Here, $\divg:\sder_n\to\tra_n$ is the \emph{divergence map} defined in \cite{AT}, and $\delta:\tra_1\to\tra_2$ is the cosimplicial differential also introduced in \cite{AT}.
Explicitly, for $f(x)\in\tra_1$, we have $\delta(f(x))=\tr(f(x)-f(x+y)+f(y))\in\tra_2$.
For the definition of the divergence map, see \cite{AT}.

We next consider symmetric group actions on $\sdern$. Throughout the following discussion, assume that $n\geq 1$.
For each $\sigma\in \mathfrak{S}_n$, we denote by the same symbol $\sigma$ the automorphism
of $\lie_n$ determined by $x_k\mapsto x_{\sigma(k)}$.
The group $\mathfrak{S}_n$ acts on $\sdern$ by conjugation, $\sigma u:=\sigma\circ u\circ\sigma^{-1}$.
Explicitly, for $u=(a_1,\dots,a_n)\in\sdern$, we have
\[
  \sigma u
  =\bigl(\sigma(a_{\sigma^{-1}(1)}),\dots,
         \sigma(a_{\sigma^{-1}(n)})\bigr).
\]

Set $x_{n+1}:=-(x_1+\cdots+x_n)$, and let $s$ be the automorphism of $\lie_n$
that exchanges $x_1$ and $x_{n+1}$ and fixes $x_2,\dots,x_n$.
Let $\sdern^{\geq 2}$ be the Lie subalgebra consisting of all
$u=(a_1,\dots,a_n)\in\sdern$ for which the weight-$1$ part of each component is $0$.
Define the involution $\theta$ on $\sdern$ corresponding to the transposition
$\theta=(1\,\,n+1)\in \mathfrak{S}_{n+1}$ by
\begin{equation}\label{eq:theta-sder}
  \theta u
  :=\bigl(-s(a_1),\,s(a_2-a_1),\,\dots,\,s(a_n-a_1)\bigr).
\end{equation}
The map $\theta$ is a Lie algebra automorphism of $\sder_n$.
Moreover, a direct computation shows that $\theta$ is an involution, i.e., $\theta^2=\id_{\sder_n}$.
The case $n=2$ is proved in \cite[Lemma~4.6]{Re}.
Since the same argument applies in the general case, we omit the proof.
On $\sdern^{\geq 2}$, the above $\mathfrak{S}_n$-action extends to an $\mathfrak{S}_{n+1}$-action
by Lie algebra automorphisms by assigning $\theta$ to $(1\,\,n+1)$.

In particular, when $n=2$, writing $x=x_1$, $y=x_2$,
the involution corresponding to the transposition $(1\,3)$ that exchanges
$x$ and $-x-y$ is given by
\[
  \theta(a,b)
  =\bigl(-a(-x-y,y),\,b(-x-y,y)-a(-x-y,y)\bigr).
\]
\begin{rem}
  The $\mathfrak{S}_n$-action on $\sder_n$ does not extend to an $\mathfrak{S}_{n+1}$-action
via the involution $\theta$ defined above. Indeed, for $n=2$, consider
\[
  \mathbf{t}_{12}:=(y,x)\in\sder_2.
\]
In the normalized representation, we obtain
\[
  \tau_{12}\mathbf{t}_{12}=\mathbf{t}_{12},
  \qquad
  \theta\mathbf{t}_{12}=-\mathbf{t}_{12},
\]
where $\tau_{12}$ denotes the involution corresponding to the
transposition $(1\,2)\in S_3$.
  Consequently,
  \[
    (\theta\tau_{12})^3\mathbf{t}_{12}
    =-\mathbf{t}_{12}.
  \]
  However,
  \[
    ((1\,3)(1\,2))^3=1\in S_3,
  \]
  so $\theta$ and $\tau_{12}$ do not define an $S_3$-action on $\sder_2$.
  This failure arises from the normalization required when applying
  the definition of $\theta$ in~\eqref{eq:theta-sder}.
\end{rem}
We let $\mathfrak{S}_{n+1}$ act on $\tra_n$ by permuting
$x_1,\dots,x_{n+1}$ subject to the relation $x_1+\cdots+x_{n+1}=0$.
The following proposition holds.

\begin{prop}\label{prop:symmetric-action-krv}
\emph{Set
$\krvn^{\geq 2}:=\krvn\cap\sdern^{\geq 2}$,
$(\krvt)^{\geq 2}:=\krvt\cap\sder_2^{\geq 2}$.
Then the following statements hold.}
  \begin{itemize}
    \item[(1)] \emph{The divergence $\divg\colon\sdern\to\tra_n$ is $\mathfrak{S}_n$-equivariant,
    and its restriction to $\sdern^{\geq 2}$ is $\mathfrak{S}_{n+1}$-equivariant.
    In particular, each $\sigma\in S_{n}$ preserves $\krvn$,
    and each $\sigma\in S_{n}$ and $\theta$ preserve $\krvn^{\geq 2}$.}

    \item[(2)] \emph{When $n=2$, the involution $\tau_{12}$ corresponding to $(1\,2)\in S_{3}$ preserves $\krvt$,
    and both $\tau_{12}$ and $\theta$ preserve $(\krvt)^{\geq 2}$.
    Consequently, these involutions define an $S_3$-action on $(\krvt)^{\geq 2}$.}
  \end{itemize}
\end{prop}

This proposition is the case $k=1$ of Theorem~\ref{thm:main}.

\begin{rem}
  Statement $(2)$ is mentioned in \cite[Remark~16.10]{EF}, and a proof is given in \cite[Theorem~4.9]{Re}.
  Statement~(1) of Proposition~\ref{prop:symmetric-action-krv} can be proved by the same argument as statement~(2).
\end{rem}
\section{Graph complexes and Felder's filtration}\label{section:graph cpx}
In this section, we first review the graph complexes considered in this paper.
We then review the formulation of the Kashiwara--Vergne Lie algebra in terms of graph complexes introduced in \cite{sw}, as well as the definition of Felder's descending filtration on the Kashiwara--Vergne Lie algebra given in \cite{Fe}.
Further details on the graph complex formulation of the Kashiwara--Vergne Lie algebra are provided in the appendix.

Throughout this paper, a graph means an undirected graph without self-loops or double edges. Combinatorially, this is defined as follows.
\begin{dfn}[Graph]
    Let $V$ be a finite set. A pair $\Gamma=(V,E)$ consisting of $V$ and a family $E$ of two-element subsets of $V$ is called a \emph{graph}. The elements of $V$ are called the \emph{vertices} of $\Gamma$, and the elements of $E$ are called the \emph{edges} of $\Gamma$.
\end{dfn}

We write $\Gamma_1\cong \Gamma_2$ to indicate that the graphs $\Gamma_1$, $\Gamma_2$ are isomorphic. In what follows, we will frequently consider isomorphism classes of graphs and may denote the isomorphism class of a graph $\Gamma$ simply by $\Gamma$. In this case, we may write $\Gamma_1=\Gamma_2$.

A connected graph $T=(V,E)$ with first Betti number $0$ is called a \emph{tree}.
For a tree $T=(V,E)$ and a univalent vertex $r\in V$, the pair $(T,r)$ is called a \emph{rooted tree}, and $r$ is called its \emph{root}.
A univalent vertex other than the root is called a \emph{leaf}.
A rooted tree in which every vertex other than the leaves and the root is trivalent is called a \emph{trivalent tree}.
We define an ordering of a graph as follows.
\begin{dfn}
  Let $n\ge 0$.
  Set $[n]:=\{1,\dots,n\}$ for $n\ge 1$ and $[0]:=\emptyset$.
  Let $\Gamma$ be a graph with edge set $E$.
  A bijection $\varepsilon:E\to [\# E]$ is called an \emph{ordering} of $\Gamma$.
  The pair $(\Gamma,\varepsilon)$ is called an \emph{ordered graph}.
\end{dfn}

Let $n\geq1$, and let $(\Gamma,\varepsilon)$ be an ordered graph.
Suppose that $n$ distinct vertices of $\Gamma$ are labeled $x_1,\dots,x_n$.
The labeled vertices are called \emph{external vertices}, and the remaining vertices are called \emph{internal vertices}.
The ordered graph $(\Gamma,\varepsilon)$ with $n$ external vertices is called an \emph{$n$-graph}.
An isomorphism of $n$-graphs is a graph isomorphism that preserves the edge ordering and the labels of the external vertices.
\begin{dfn}\label{def:weight}
  Let $\Gamma$ be an $n$-graph.
  Let $V_{\text{int}}$ be the set of internal vertices of $\Gamma$, and let $E$ be its edge set.
  The \emph{weight} of $\Gamma$ is defined by
  \[
  \wt(\Gamma):=\#E-\#V_{\text{int}}.
  \]
\end{dfn}
Let $\gra(n)$ denote the quotient of the $\KK$-vector space generated by the isomorphism classes of $n$-graphs by the relations
\[
(\Gamma,\varepsilon)=\sgn(\sigma)(\Gamma,\sigma\circ\varepsilon),
\]
and let $\hatgra(n)$ denote its completion with respect to graph weight.
We often write simply $\Gamma$ for an $n$-graph $(\Gamma,\varepsilon)$ or its equivalence class.
When $n=1,2$, we sometimes denote the external vertex labels $x_1,x_2$ by $x,y$, respectively.
\begin{dfn}[Admissible graphs]\label{dfn:adm.graph.}
  An $n$-graph $\Gamma$ is called an \emph{admissible $n$-graph}, or simply an \emph{admissible graph}, if it satisfies the following conditions:
  \begin{enumerate}
    \item[(1)] Every internal vertex has valence at least $3$ (the trivalence condition).
    \item[(2)] Every internal vertex is connected by a path to at least one external vertex.
  \end{enumerate}
  Let $\triv(n)$ be the subspace of $\gra(n)$ spanned by the graphs satisfying trivalence condition, and let $\hattriv(n)$ be its closure in $\hatgra(n)$ with respect to graph weight.
  Thus $\hattriv(n)$ allows connected components consisting entirely of internal vertices.
\end{dfn}
  
For an $n$-graph $\Gamma=(V,E)$, define its degree by
\[
|\Gamma|:=2\#V_{\text{int}}-\#E+1.
\]
This degree makes $\hatgra(n)$ and $\hattriv(n)$ into graded vector spaces.
Let $\hatgra^{d}(n)$ and $\hattriv^{d}(n)$ denote their respective subspaces of degree $d$.

We next define vertex splitting and use it to define the differential.
Let $\Gamma\in\hatgra^{d}(n)$ be an $n$-graph, and let $v\in V$ be a vertex of $\Gamma$.
 For $v\in V$, let $N(v)$ denote the set of all edges having $v$ as an endpoint, and call it the \emph{neighborhood} of $v$.
A map $s_v:N(v)\to\{v_1,v_2\}$ from the neighborhood $N(v)$ of $v$ to a two-element set $\{v_1,v_2\}$ is called a \emph{partition} of $N(v)$.
Set $V_v:=(V\setminus\{v\})\sqcup\{v_1,v_2\}$.
Let $s$ be a partition.
For $i=1,2$, set $N_i:=\{\{x,v_i\}\mid \{x,v\}\in N(v), s_v\{x,v\}=v_i\}$.
Define
$$E_{s_v}:=(E\setminus N(v))\sqcup (N_1\sqcup N_2)\sqcup\{\{v_1,v_2\}\}$$
and set $\Gamma_{s_v}:=(V_v, E_{s_v})$.
The ordering of $\Gamma$ naturally induces an ordering of $\Gamma_{s_v}$ by placing the new edge $\{v_1,v_2\}$ last.
If $v$ is an internal vertex, declaring both $v_1$ and $v_2$ to be internal vertices makes $\Gamma_{s_v}$ an $n$-graph.
If $v$ is an external vertex $v=x_i$, we likewise obtain an $n$-graph $\Gamma_{s_v}$ by setting $v_1=x_i$.
It follows immediately from the definition that $|\Gamma_{s_v}|=|\Gamma|+1$.
\begin{dfn}[Vertex splitting]
  Let $\Gamma\in\hatgra^{d}(n)$ be an $n$-graph, and let $v\in V$ be a vertex of $\Gamma$. Define
  \[
  S_{v}(\Gamma):=\sum_{s:\text{partition of $N(v)$}}\Gamma_{s_v}\in\hatgra^{d+1}(n)
  \]
  and call $S_{v}(\Gamma)$ the \emph{splitting} of $\Gamma$ at $v$.
  We extend this operation linearly to general elements.
\end{dfn}
We now define the differential of $\Gamma$ as follows.
\begin{dfn}[Differential]\label{dfn:Differential}
  The \emph{differential} $D(\Gamma)$ of $\Gamma\in\hatgra^{d}(n)$ is defined by
  \begin{equation}\label{eq:full-splitting}
  D(\Gamma):=\frac{1}{2}\sum_{u\in V_{\text{int}}}S_{u}(\Gamma)+\sum_{i=1}^{n}S_{x_i}(\Gamma)\in\hatgra^{d+1}(n).
  \end{equation}
\end{dfn}
Thus, an external vertex splits into one external vertex and one internal vertex joined by an edge, and we sum over all possible ways of reattaching the incident edges to the two new vertices.
Similarly, an internal vertex splits into two internal vertices joined by an edge, and we sum over all possible ways of reattaching the edges incident to the original vertex.
\begin{rem}\label{rem:1/2}
  The factor $\frac{1}{2}$ in the internal vertex splitting terms in the definition of $D$ compensates for double counting: for every term in $S_{u}(\Gamma)$, exchanging $v_1$ and $v_2$ yields a term in $S_{u}(\Gamma)$ represented by an isomorphic graph.
\end{rem}
Let $i:\hattriv(n)\hookrightarrow\hatgra(n)$ be the canonical inclusion and
$\pi:\hatgra(n)\to\hattriv(n)$ the projection that discards graphs with an internal vertex of valence less than three.
We define the differential on $\hattriv(n)$ by
\begin{equation}\label{eq:admissible-splitting}
  d:=\pi\circ D\circ i:\hattriv(n)\to\hattriv(n).
\end{equation}
These operators are known to satisfy $D^2=0$ and $d^2=0$, respectively.
Indeed, if $e_1$ and $e_2$ denote the two edges added by two successive vertex splittings,
the terms obtained by adding $e_1$ first and then $e_2$
cancel with those obtained by adding $e_2$ first and then $e_1$.
The two terms have equal coefficients, and their edge orderings
differ only by the transposition of $e_1$ and $e_2$, so their contributions cancel.
For details, see \cite{sw} or \cite{Wi}.
Vertex splitting preserves the property of having an internal vertex of valence at most two.
Indeed, if such a vertex is split, the valences of the two resulting vertices sum to at most four, so at least one of them has valence at most two.
If another vertex is split, the original vertex retains its valence.
Thus $D(\ker\pi)\subseteq\ker\pi$.
So, we obtain $\pi D=\pi Di\pi$.
It follows that
$
  d^2=\pi Di\pi Di=\pi D^2i=0.
$
Hence $(\hatgra(n),D)$ and $(\hattriv(n),d)$ are chain complexes.
\begin{ex}[Example of the differential]
In the diagrams below, the white vertices $x,y$ are external vertices, while the black vertices are internal vertices.
The numbers on the edges specify their order.
Let $\Gamma$ be the $2$-graph consisting of a single edge joining the two external vertices.
Then
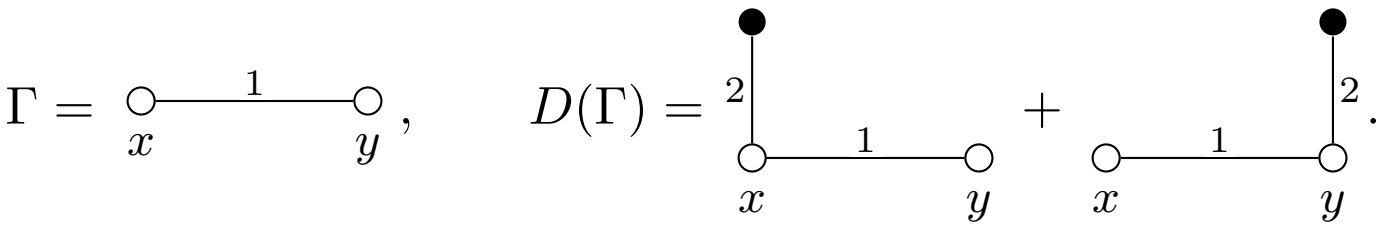
\[
  \Gamma=
\begin{tikzpicture}[baseline=(current bounding box.center),scale=1,
  every node/.style={font=\small},
  ext/.style={circle,draw,fill=white,inner sep=1.8pt},
  int/.style={circle,fill=black,inner sep=1.8pt}]
  \node[ext,label=below:{$x$}] (x) at (0,0) {};
  \node[ext,label=below:{$y$}] (y) at (1.5,0) {};
  \draw (x) -- node[midway,above,fill=white,inner sep=1pt] {\scriptsize $1$} (y);
\end{tikzpicture},
\qquad
  D(\Gamma)=
\begin{tikzpicture}[baseline=(current bounding box.center),scale=1,
  every node/.style={font=\small},
  ext/.style={circle,draw,fill=white,inner sep=1.8pt},
  int/.style={circle,fill=black,inner sep=1.8pt}]
  \node[ext,label=below:{$x$}] (x) at (0,0) {};
  \node[ext,label=below:{$y$}] (y) at (1.5,0) {};
  \node[int] (u) at (0,0.9) {};
  \draw (x) -- node[midway,above,fill=white,inner sep=1pt] {\scriptsize $1$} (y);
  \draw (x) -- node[midway,left,fill=white,inner sep=1pt] {\scriptsize $2$} (u);
\end{tikzpicture}
+
\begin{tikzpicture}[baseline=(current bounding box.center),scale=1,
  every node/.style={font=\small},
  ext/.style={circle,draw,fill=white,inner sep=1.8pt},
  int/.style={circle,fill=black,inner sep=1.8pt}]
  \node[ext,label=below:{$x$}] (x) at (0,0) {};
  \node[ext,label=below:{$y$}] (y) at (1.5,0) {};
  \node[int] (u) at (1.5,0.9) {};
  \draw (x) -- node[midway,above,fill=white,inner sep=1pt] {\scriptsize $1$} (y);
  \draw (y) -- node[midway,right,fill=white,inner sep=1pt] {\scriptsize $2$} (u);
\end{tikzpicture}.
\]
Indeed, the terms in which the original edge is attached to the newly created internal vertex cancel each other because they differ only by a transposition of the two edges in the edge ordering.
This establishes the above equality.
Every term of $D(\Gamma)$ has an internal vertex of valence less than three, so $d(\Gamma)=0$.
\end{ex}
For an $n$-graph graph $\Gamma$, let $\Gamma_{\text{int}}$ denote the graph obtained by removing the external vertices and attaching a distinct new vertex to each resulting free end of an edge.
We call $\Gamma_{\text{int}}$ the \emph{interior} of $\Gamma$.
\begin{ex}
  Consider the following admissible $2$-graph and its interior:
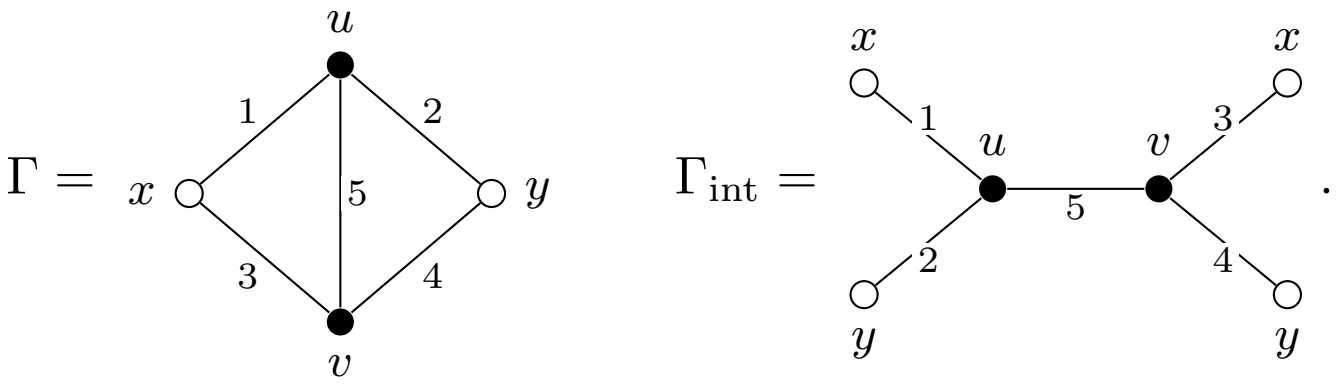
\[
  \Gamma=
\begin{tikzpicture}[baseline=(current bounding box.center),scale=1,
  every node/.style={font=\small},
  ext/.style={circle,draw,fill=white,inner sep=1.8pt},
  int/.style={circle,fill=black,inner sep=1.8pt}]
  \node[ext,label=left:{$x$}] (x) at (-1,0) {};
  \node[ext,label=right:{$y$}] (y) at (1,0) {};
  \node[int,label=above:{$u$}] (u) at (0,0.85) {};
  \node[int,label=below:{$v$}] (v) at (0,-0.85) {};
  \draw (x) -- node[midway,above left,fill=white,inner sep=1pt] {\scriptsize $1$} (u);
  \draw (y) -- node[midway,above right,fill=white,inner sep=1pt] {\scriptsize $2$} (u);
  \draw (x) -- node[midway,below left,fill=white,inner sep=1pt] {\scriptsize $3$} (v);
  \draw (y) -- node[midway,below right,fill=white,inner sep=1pt] {\scriptsize $4$} (v);
  \draw (u) -- node[midway,right,fill=white,inner sep=1pt] {\scriptsize $5$} (v);
\end{tikzpicture}
  \qquad
  \Gamma_{\text{int}}=
\begin{tikzpicture}[baseline=(current bounding box.center),scale=1,
  every node/.style={font=\small},
  ext/.style={circle,draw,fill=white,inner sep=1.8pt},
  int/.style={circle,fill=black,inner sep=1.8pt}]
  \node[int,label=above:{$u$}] (u) at (-0.55,0) {};
  \node[int,label=above:{$v$}] (v) at (0.55,0) {};
  \node[ext,label=above:{$x$}] (a) at (-1.4,0.7) {};
  \node[ext,label=below:{$y$}] (b) at (-1.4,-0.7) {};
  \node[ext,label=above:{$x$}] (c) at (1.4,0.7) {};
  \node[ext,label=below:{$y$}] (d) at (1.4,-0.7) {};
  \draw (a) -- node[midway,above,fill=white,inner sep=1pt] {\scriptsize $1$} (u);
  \draw (b) -- node[midway,below,fill=white,inner sep=1pt] {\scriptsize $2$} (u);
  \draw (c) -- node[midway,above,fill=white,inner sep=1pt] {\scriptsize $3$} (v);
  \draw (d) -- node[midway,below,fill=white,inner sep=1pt] {\scriptsize $4$} (v);
  \draw (u) -- node[midway,below,fill=white,inner sep=1pt] {\scriptsize $5$} (v);
\end{tikzpicture}.
\]
Deleting $x$ and $y$ separates their incident edge endpoints into four distinct univalent vertices.
The labels $x,y$ in the right-hand diagram indicate the original external vertices; equally labeled leaves remain distinct.
\end{ex}
\begin{dfn}[Internally connected graphs]\label{icg}
  An $n$-graph $\Gamma$ is called \emph{internally connected} if $\Gamma_{\text{int}}$ is connected.
  Let $\ICG(n)$ denote the closed subspace of $\hattriv(n)$ generated by internally connected admissible graphs.
\end{dfn}
\begin{rem}\label{naibuchoutennganain-graph}
  The only internally connected graphs without internal vertices are those consisting of a single edge joining two external vertices, together with any remaining external vertices.
  In particular, for $\ICG(2)$, the only such graph is
  
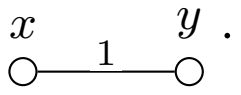
\[
  \begin{tikzpicture}[baseline=(current bounding box.center),scale=1,
  every node/.style={font=\small},
  ext/.style={circle,draw,fill=white,inner sep=1.8pt},
  int/.style={circle,fill=black,inner sep=1.8pt}]
  \node[ext,label=above:{$x$}] (x) at (-0.55,0) {};
  \node[ext,label=above:{$y$}] (y) at (0.55,0) {};
  \draw (x) -- node[midway,above,fill=white,inner sep=1pt] {\scriptsize $1$} (y);
\end{tikzpicture}.
  \]
\end{rem}
Vertex splitting in the differential $d$ on $\hattriv(n)$ preserves internal connectedness and the existence of paths from internal vertices to external vertices.
Thus $(\ICG(n),d)$ is a subcomplex of $(\hattriv(n),d)$.

Next, we recall the definition of a filtration on $(\ICG(n),d)$ and describe $\sder_n$ in terms of the associated spectral sequence.

\begin{dfn}
  For an internally connected graph $\Gamma$, we denote the first Betti number of $\Gamma_{\text{int}}$ by $l(\Gamma)$ and call it the \emph{internal loop number} of $\Gamma$.
\end{dfn}
\begin{rem}\label{loopnumberofint}
  Let $V_{\text{int}}$ be the set of internal vertices of $\Gamma$, and let $E_{\text{int}}$ be the set of edges joining two internal vertices. If $\#V_{\text{int}}\ge 1$, then
  \[
  l(\Gamma)=\#E_{\text{int}}-\#V_{\text{int}}+1.
  \]
\end{rem}
For $k\ge0$, let $F_{k}(n)$ be the closed subspace of $\ICG(n)$ spanned by $n$-graphs of internal loop number at least $k$.
This defines a descending filtration
$$
\dots\subset F_{k}(n)\subset\dots\subset F_{1}(n)\subset F_{0}(n)=\ICG(n).
$$
Let $F^{m}_{k}(n)$ denote the closed subspace of $F_{k}(n)$ spanned by $n$-graphs of degree $m$.
By the definition of the differential $d$ in (\ref{eq:admissible-splitting}), we have
$
d(F^{m}_{k}(n))\subset F^{m+1}_{k}(n).
$
Thus, $(\ICG(n),d)$ is a filtered complex.
Let $\loopL_k(n)$ be the closed subspace of $\ICG(n)$ spanned by graphs
with exactly $k$ internal loops. Then there is a natural projection
\[
  \pi_k:\ICG(n)\to\loopL_k(n).
\]
Let $i\ge0$.
For an internally connected graph $\Gamma\in\ICG(n)$ with internal loop number $k$, define
$
d_i(\Gamma):=\pi_{k+i}(d(\Gamma))
\in\loopL_{k+i}(n)\subset\ICG(n).
$
Extending this definition continuously and linearly, we obtain a map
$
d_i:\ICG(n)\to\ICG(n).
$
Since
\begin{equation}\label{eq:directsum}
  \ICG(n)=\overline{\bigoplus_{k\ge0}\loopL_k(n)},
\end{equation}
we have
$d(\Gamma)=\sum_{i\ge0}d_i(\Gamma)$ for every internally connected graph $\Gamma\in\ICG(n)$. 
Here, the overline on the right-hand side of \eqref{eq:directsum} denotes the closure with respect to the weight(cf. Definition~\ref{def:weight}).

Moreover, by internal connectedness, splitting an external vertex of an internally connected graph $\Gamma=(V,E)$ always increases the internal loop number by at least one.
In contrast, splitting an internal vertex does not change the internal loop number.
Thus, $d_0$ consists of splittings of internal vertices.
Let $(\gr\ICG(n),d_0)$ denote the associated graded chain complex of the filtered complex $(\ICG(n),d)$. 
By Lemma~\ref{lemma:gr_p^pnokuukan}, we have $d_0(\gr_p\ICG^{p}(n))=0$ for any $p\in\ZZ_{\ge0}$.
In \cite{sw}, an explicit isomorphism

\begin{align}\label{equation:varphi}
  \varphi:E^{0,0}_1(n)\to\sder_n
\end{align}
is constructed.
Furthermore, concerning $E^{1,0}_1(n)$, an embedding
\begin{align}\label{equation:iota}
  \iota: E^{1,0}_{1}(n)\hookrightarrow\tra_n
\end{align}
is constructed. Here, $E^{p,q}_{1}(n)$ is the first page of the spectral sequence associated with $(\ICG(n),d)$.
Since the explicit definitions of these maps will be used in the subsequent discussion, we give them in detail in Appendix~\ref{appendix:The spectral sequence and special derivations}.
See also the appendix in \cite{Fe}.

Next, we recall the formulation of the Kashiwara--Vergne Lie algebra in terms of graph complexes.
Let $\nabla: E^{p,q}_{1}\to E^{p+1,q}_{1}$ denote the differential on the first page of the spectral sequence of $\ICG(n)$.
The following holds.
\begin{prop}[\cite{sw}]\label{divnablakakanzusiki}
\emph{The following diagram commutes:
\[
 \begin{tikzpicture}[baseline=(current bounding box.center)]
		\begin{scope}[decoration={
				markings,
				mark=at position 1.0 with {\arrow{>}}}
			] 
			\node (10) at (0,-3.5) {$E^{1,0}_{1}(n)$};
			\node (tr) at (2,-3.5) {$\tra_n$};
			\node (00) at (0,-2){$E^{0,0}_{1}(n)$};
			\node (sder) at (2,-2){$\sder_n$};
			\draw[postaction=decorate] (00)   -- node[midway,above] {$\varphi$} (sder);
\draw[postaction=decorate] (00)   -- node[midway,left]  {$\nabla$} (10);
\draw[postaction=decorate] (sder) -- node[midway,right] {$\divg$} (tr);
\draw[postaction=decorate] (10)   -- node[midway,above] {$\iota$} (tr);
		\end{scope}
	\end{tikzpicture}.
\]
}
\end{prop}
Consequently, the Kashiwara–Vergne Lie algebra $\krv_n$ is isomorphic to the kernel of $\nabla$.

We recall the three coface maps $\delta_0,\delta_1,\delta_2:\ICG(1)\to\ICG(2)$ from \cite{sw}. Each is a chain map.
The map $\delta_0$ relabels the external vertex as $y$ and adds an isolated external vertex labeled $x$, while $\delta_2$ adds an isolated external vertex labeled $y$.
The map $\delta_1$ splits the external vertex into two external vertices labeled $x$ and $y$, without adding an edge between them, and sums over all ways of reattaching the incident edges to these vertices.
Define the \emph{cosimplicial differential} by
\[
  \delta:=\delta_0-\delta_1+\delta_2.
\]
The induced map $\delta:E^{p,q}_{1}(1)\to E^{p,q}_{1}(2)$ satisfies the following.
\begin{prop}[\cite{sw}]\label{deltakakanzushiki}
\emph{The following diagram commutes:
\[
 \begin{tikzpicture}[baseline=(current bounding box.center)]
		\begin{scope}[decoration={
				markings,
				mark=at position 1.0 with {\arrow{>}}}
			] 
			\node (10) at (0,-3.5) {$E^{1,0}_{1}(2)$};
			\node (tr) at (2,-3.5) {$\tra_{2}$};
			\node (00) at (0,-2){$E^{1,0}_{1}(1)$};
			\node (sder) at (2,-2){$\tra_1$};
			\draw[postaction=decorate] (00)   -- node[midway,above] {$\iota$} (sder);
\draw[postaction=decorate] (00)   -- node[midway,left]  {$\delta$} (10);
\draw[postaction=decorate] (sder) -- node[midway,right] {$\delta$} (tr);
\draw[postaction=decorate] (10)   -- node[midway,above] {$\iota$} (tr);
		\end{scope}
	\end{tikzpicture}.
\]
}
\end{prop}

In \cite{Fe}, using these formulations, Felder defined descending filtrations on $\krv_n,\krvt$ as follows.
\begin{dfn}[\cite{Fe}]\label{def:felder-filtration}
  Define the vector subspace $\krvnk$ of $\krvn$ by
  \[
    \krvnk:=\left\{\varphi([X_0])\in\sder_n\ \middle|\
    \begin{aligned}
      &X_0\in\loopL_0(n),\\
      &\exists\, X\in\ICG(n)\ \text{such that}\\
      &|X|=0,\quad X\equiv X_0\pmod{F_1(n)},\\
      &dX\equiv 0\pmod{F_{k+1}(n)}
    \end{aligned}\right\}.
  \]
  Similarly, define the vector subspace $\krvtk$ of $\krvt$ by
  \[
    \krvtk:=\left\{\varphi([X_0])\in\sder_2\ \middle|\
    \begin{aligned}
      &X_0\in\loopL_0(2),\\
      &\exists\, (X,Y)\in\ICG(2)\times\ICG(1)\\
      &\text{such that } |X|=0,\quad X\equiv X_0\pmod{F_1(2)},\\
      &dX\equiv\delta Y\pmod{F_{k+1}(2)}
    \end{aligned}\right\}.
  \]
\end{dfn}
In \cite{Fe}, it was shown that $\krvn^{1}=\krvn$ and $\krvt^{1}=\krvt$. Moreover, $\krvnk$ and $\krvtk$ were shown to be Lie subalgebras of $\krvn$ and $\krvt$, respectively.
\section{Algebraic formulation of $n$-graphs}
To simplify the subsequent discussion, we give an algebraic formulation of $n$-graphs in this section.
Throughout, let $m\ge 0$. For $m\ge1$, set
\[
\widetilde{V}_{m,n}:=\text{span}_{\KK}\{e_{i,j},\,e_{i,\bar{k}},\,e_{\bar{k},\bar{l}}\mid 1\le i, j\le m,\,1\le k,l\le n\}.
\]
Here, $e_{i,j},\,e_{i,\bar{k}},\,e_{\bar{k},\bar{l}}$ are formal variables.
For $m=0$, define
\[
\widetilde{V}_{0,n}:=\text{span}_{\KK}\{e_{\bar{k},\bar{l}}\mid \,1\le k,l\le n\}.
\]
Let $V_{m,n}$ be the quotient of $\widetilde{V}_{m,n}$ by the following relations:
\begin{itemize}
  \item[(1)] $e_{i,j}=e_{j,i}$ for all $1\le i, j\le m$, and
  $e_{\bar{k},\bar{l}}=e_{\bar{l},\bar{k}}$ for all $1\le k,l\le n$,
  \item[(2)] $e_{i,i}=0$ for all $1\le i\le m$, and
  $e_{\bar{k},\bar{k}}=0$ for all $1\le k\le n$,
\end{itemize}
and let $\bigwedge V_{m,n}$ denote the exterior algebra generated by $V_{m,n}$.
Let $\mathfrak{S}_{m}$ be the symmetric group on $m$ letters.
Define an $\mathfrak{S}_{m}$-action on $V_{m,n}$ by
\[
\sigma(e_{i,j}):=e_{\sigma(i),\sigma(j)},\quad
  \sigma(e_{i,\bar k}):=e_{\sigma(i), \bar k},\quad
  \sigma(e_{\bar k,\bar l}):=e_{\bar k,\bar l}
\]
for $1\le i, j\le m$, $1\le k,l\le n$.
Here, $S_0$ is understood to be the trivial group.
This induces an $\mathfrak{S}_{m}$-action on $\bigwedge V_{m,n}$.
Define the space of coinvariants by
$$\Lambda_{m,n}:=\left(\bigwedge V_{m,n}\right)/\mathfrak{S}_{m}.$$
For an $n$-graph $\Gamma=(V,E)$ with $m$ internal vertices,
provide its internal vertices with distinct labels from $1$ to $m$
and write $V_{\text{int}}:=\{u_1,\dots,u_m\}$.
If $E\ne \emptyset$, represent each edge $\{u_i,u_j\}\in E$
joining two internal vertices by $e_{i,j}\in V_{m,n}$,
each edge $\{u_i,x_k\}\in E$ joining an internal vertex to an external vertex
by $e_{i,\bar k}\in V_{m,n}$,
and each edge $\{x_k,x_l\}\in E$ joining two external vertices
by $e_{\bar k,\bar l}$.
Take the exterior product of the corresponding elements of $V_{m,n}$ in the order prescribed by the edge ordering of $\Gamma$.
This gives an element of $\bigwedge V_{m,n}$ associated with $\Gamma$, whose image under the projection defines an element $\psi(\Gamma)$ of $\Lambda_{m,n}$.
If $\Gamma$ has no edges, define $\psi(\Gamma)=1\in\Lambda_{m,n}$.
Since $\Lambda_{m,n}$ is the space of coinvariants under the $\mathfrak{S}_{m}$-action, $\psi(\Gamma)$ is independent of the labeling of the internal vertices.
Thus, denoting by $\gra(m,n)$ the subspace of $\gra(n)$ spanned by graphs with $m$ internal vertices, we obtain a linear map
\[
  \psi:\gra(m,n)\to\Lambda_{m,n}.
\]
The following holds.
\begin{lem}\label{lem:gaisekidaisuutonodoukei}
\emph{For every $m\ge0$, the linear map
  \[
  \psi: \gra(m,n)\to\Lambda_{m,n}
  \]
  is an isomorphism.}
\end{lem}
\begin{proof}
Set $V:=[m]\sqcup\{x_1,\dots,x_n\}$, and consider graphs with vertex set $V$.
For an exterior monomial $\omega$ in the edge generators of $\bigwedge V_{m,n}$, construct a graph $\rho(\omega)=(V,E)$ by joining the vertices corresponding to the indices of each factor.
The edge ordering is induced by the order of the factors in $\omega$.
Passing to the isomorphism class of this $n$-graph yields $\rho(\omega)\in\gra(m,n)$.
Define $\rho(1)$ to be the edgeless $n$-graph $(V,\emptyset)$.
Extending linearly gives a linear map
\[
 \rho:\Lambda_{m,n}\to\gra(m,n).
\]
It is straightforward to verify that this map is the inverse of $\psi$.
\end{proof}

We next realize vertex splitting on $\Lambda_{m,n}$ and give an algebraic formulation of the differential $D$.
To simplify the subsequent discussion, we regard $\bigwedge V_{m,n}$ as a $\KK$-subalgebra of $\bigwedge V_{m+1,n}$ via the natural embedding $\bigwedge V_{m,n}\hookrightarrow\bigwedge V_{m+1,n}$ that preserves the indices.
Similarly, we regard $\Lambda_{m,n}$ as a vector subspace of $\Lambda_{m+1,n}$ via the induced embedding $\Lambda_{m,n}\hookrightarrow\Lambda_{m+1,n}$.

For $1\le i\le m$, define a $\KK$-algebra homomorphism
$s_{i}:\bigwedge V_{m,n}\to\bigwedge V_{m+1,n}$
as follows.
It suffices to specify the images of the generators.
For $1\le i\ne j\le m$ and $1\le k\le n$, set
\begin{align*}
  s_{i}(e_{i,j}):=e_{i,j}+e_{m+1,j},\quad s_i(e_{i,\bar k}):=e_{i,\bar k}+e_{m+1,\bar k}
\end{align*}
and let $s_i$ fix all remaining generators.
This defines a $\KK$-algebra homomorphism $s_i$.
Similarly, for $1\le k\le n$, define a $\KK$-algebra homomorphism
$s_{\bar k}:\bigwedge V_{m,n}\to\bigwedge V_{m+1,n}$
by setting
\begin{align*}
  s_{\bar k}(e_{i,\bar k}):=e_{i,\bar k}+e_{i,m+1},\quad s_{\bar k}(e_{\bar k,\bar l}):=e_{\bar k,\bar l}+e_{m+1,\bar l}
\end{align*}
for $1\le i\le m$ and $1\le k\ne l\le n$, and letting $s_{\bar k}$ fix all remaining generators.

For $\omega\in\bigwedge V_{m,n}$, define
\[
S_i(\omega):=s_{i}(\omega)\wedge e_{i,m+1},\quad S_{\bar k}(\omega):=s_{\bar k}(\omega)\wedge e_{m+1,\bar k}
\]
and set
\[
D'(\omega):=\frac{1}{2}\sum_{i=1}^{m}S_{i}(\omega)+\sum_{k=1}^{n}S_{\bar k}(\omega)\in\bigwedge V_{m+1,n}.
\]
By comparing the images of the generators, we see that, for every
$\sigma\in\mathfrak{S}_{m}$,
\[
  \sigma\circ s_i=s_{\sigma(i)}\circ\sigma,
  \qquad
  \sigma\circ s_{\bar k}=s_{\bar k}\circ\sigma.
\]
Here, on the left-hand sides, we regard $\sigma$ as an element of
$\mathfrak{S}_{m+1}$ by extending it to fix $m+1$.
Furthermore, the definitions of $S_i$ and $S_{\bar k}$ imply that
\[
  \sigma\circ S_i=S_{\sigma(i)}\circ\sigma,
  \qquad
  \sigma\circ S_{\bar k}=S_{\bar k}\circ\sigma.
\]
It follows that $D'\circ\sigma=\sigma\circ D'$.
Thus, $D'$ descends to a differential
\[
D:\Lambda_{m,n}\to\Lambda_{m+1,n}.
\]
Let $\Gamma\in\gra(m,n)$ be an $n$-graph whose internal vertices are labeled from $1$ to $m$.
Then, the splitting of the $i$-th internal vertex corresponds to $S_i$ on $\bigwedge V_{m,n}$.
Hence, it follows from (\ref{eq:full-splitting}) and the definition of $D'$ that the following diagram commutes:
\begin{equation}\label{Dtopsi}
  \begin{tikzpicture}[baseline=(current bounding box.center)]
		\begin{scope}[decoration={
				markings,
				mark=at position 1.0 with {\arrow{>}}}
			] 
			\node (10) at (0,0) {$\gra(m+1,n)$};
			\node (tr) at (3,2) {$\Lambda_{m,n}$};
			\node (00) at (0,2){$\gra(m,n)$};
			\node (sder) at (3,0){$\Lambda_{m+1,n}$};
			\draw[postaction=decorate] (00)   -- node[midway,above] {$\psi$} (tr);
\draw[postaction=decorate] (00)   -- node[midway,left]  {$D$} (10);
\draw[postaction=decorate] (tr) -- node[midway,right] {$D$} (sder);
\draw[postaction=decorate] (10)   -- node[midway,above] {$\psi$} (sder);
		\end{scope}
	\end{tikzpicture}.
\end{equation}

Let $\triv(m,n):=\gra(m,n)\cap\triv(n)$ be the subspace spanned by graphs with $m$ internal vertices, all of valence at least three.
Define
\[
Q_{m,n}:=\sum_{i=1}^{m}e_{m+1,i}+\sum_{k=1}^{n}e_{m+1,\bar k}\in\bigwedge V_{m+1,n}.
\]
For an $n$-graph $\Gamma\in\gra(m,n)$, let $\omega$ be the representative of $\psi(\Gamma)\in\Lambda_{m,n}$ obtained by assigning distinct labels from $1$ to $m$ to its internal vertices.
Denote the class of $\omega\wedge Q_{m,n}\in\bigwedge V_{m+1,n}$ in $\Lambda_{m+1,n}$ by
\[
\psi(\Gamma)\wedge Q_{m,n}\in\Lambda_{m+1,n}.
\]
This class is independent of the choice of representative $\omega\in\wvmn$ and of the labeling of the internal vertices. Indeed, for $\sigma\in \mathfrak{S}_{m}$, we regard $\sigma$ as an element of $\mathfrak{S}_{m+1}$ fixing $m+1$.
Then, since $\sigma(Q_{m,n})=Q_{m,n}\in\bigwedge V_{m+1,n}$, we have
\[
\sigma(\omega)\wedge Q_{m,n}
=\sigma(\omega\wedge Q_{m,n})
\in\bigwedge V_{m+1,n}.
\]
Therefore, it follows that
$\sigma(\omega)\wedge Q_{m,n}=\omega\wedge Q_{m,n}$
in $\Lambda_{m+1,n}$.
The following proposition holds.
\begin{prop}\label{prop:dtoD}
\emph{For every $\Gamma\in\triv(m,n)$, we have
  \[
  \psi(i(d(\Gamma)))=\psi(D(i(\Gamma)))-\psi(i(\Gamma))\wedge Q_{m,n}
  \in\Lambda_{m+1,n}.
  \]}
  Here $i:\triv(m,n)\hookrightarrow\gra(m,n)$ denotes the natural inclusion.
\end{prop}
\begin{proof}
By linearity, it suffices to consider a single graph $\Gamma=(V,E)$ satisfying the valence condition.
Set $R(\Gamma):=D(i(\Gamma))-i(d(\Gamma))$ in $\gra(m+1,n)$.
By the definition of $d$ in~\eqref{eq:admissible-splitting}, $R(\Gamma)$ is the sum of those terms of $D(i(\Gamma))$ in which the resulting $n$-graph has an internal vertex of valence at most two.
Since every internal vertex of $\Gamma$ has valence at least three, each such term has exactly one internal vertex of valence at most two.
Let $R_1(\Gamma)$ be the sum of the terms containing a univalent internal vertex,
and let $R_2(\Gamma)$ be the sum of those containing a bivalent internal vertex.
Then $R(\Gamma)=R_1(\Gamma)+R_2(\Gamma)$.
These sums include the coefficients appearing in the definition of $D$.

We first compute $R_1(\Gamma)$.
For each $v\in V$, let $\Gamma_v$ be the graph obtained from $\Gamma$
by adding a new internal vertex $z$ and the edge $\{v,z\}$.
The edge ordering of $\Gamma_v$ retains the original ordering,
with $\{v,z\}$ placed last.
As illustrated in Figure~\ref{fig:univalent-vertex-splitting},
the graph obtained by a splitting of $v$ that produces
a univalent internal vertex is isomorphic to $\Gamma_v$.
Thus, by Remark~\ref{rem:1/2}, we have
\[
  R_1(\Gamma)=\sum_{v\in V}\Gamma_v
\]
in $\gra(m+1,n)$.

\begin{figure}[htbp]
  \centering
  \begin{tikzpicture}[
    every node/.style={font=\small},
    original vertex/.style={
      circle,draw,fill=gray!25,
      inner sep=0pt,minimum size=7pt
    },
    new vertex/.style={
      circle,fill=black,
      inner sep=0pt,minimum size=5pt
    }
  ]
    \node[original vertex,label=above right:{$v$}]
      (v) at (0,0) {};
    \draw (-1.4,0.8) -- (v);
    \draw (-1.4,-0.8) -- (v);
    \node at (-1.1,0) {$\vdots$};

    \draw[->,thick] (0.6,0) -- (1.8,0) node[midway,above] {Split $v$};

    \node[original vertex,label=above right:{$v$}]
      (w) at (3.7,0) {};
    \node[new vertex,label=right:{$z$}]
      (z) at (5.2,0) {};
    \draw (2.3,0.8) -- (w);
    \draw (2.3,-0.8) -- (w);
    \node at (2.6,0) {$\vdots$};
    \draw (w) -- (z);
  \end{tikzpicture}
  \caption{
    A diagram of a splitting that produces a univalent internal vertex.
    Gray vertices represent internal or external vertices,
    and the black vertex represents the new internal vertex.
  }
  \label{fig:univalent-vertex-splitting}
\end{figure}
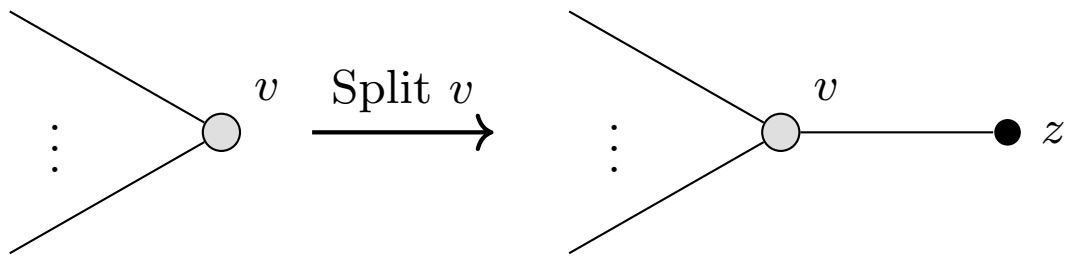

Next, we show that $R_2(\Gamma)=0$ in $\gra(m+1,n)$.
In a splitting that produces a bivalent internal vertex,
exactly one original edge is incident to that bivalent vertex.
Let $e=\{a,b\}\in E$ be this edge.
In what follows, we denote the bivalent internal vertex after splitting by $z$
and retain the notation for the original vertex for the other resulting vertex.
As illustrated in Figure~\ref{fig:bivalent-vertex-splitting},
let $\Gamma_{e,a}$ be the graph obtained by splitting $a$
and reattaching only the endpoint of $e$ at $a$
to the bivalent internal vertex $z$.
Similarly, let $\Gamma_{e,b}$ be the graph obtained by splitting $b$.
In both cases, the reattached edge retains the position of $e$
in the edge ordering, and the edge introduced by the splitting is placed last.

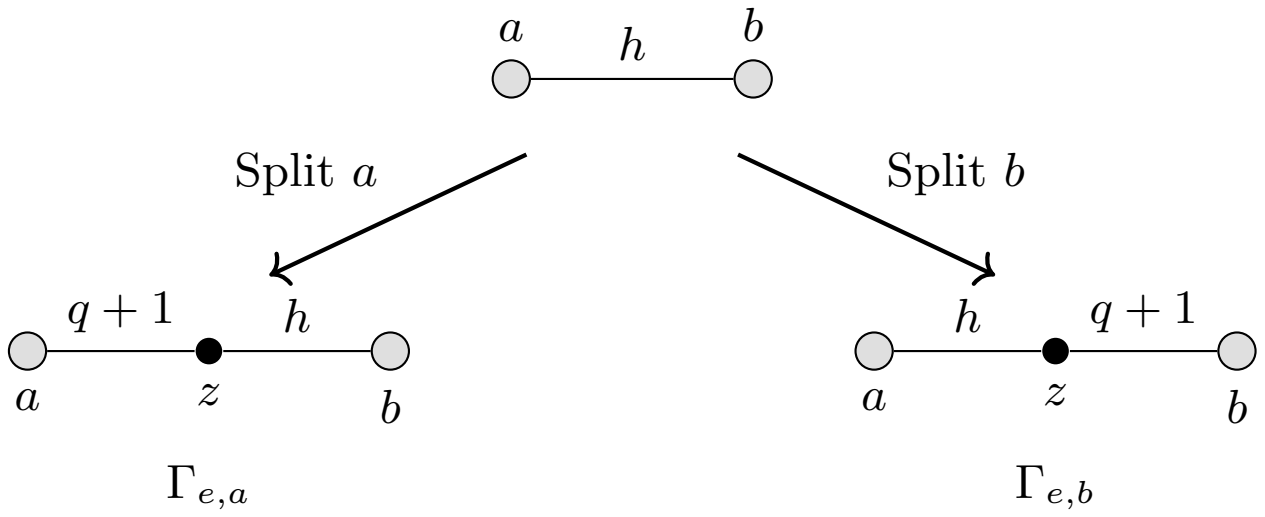
\begin{figure}[htbp]
  \centering
  \begin{tikzpicture}[
    every node/.style={font=\small},
    original vertex/.style={
      circle,draw,fill=gray!25,
      inner sep=0pt,minimum size=7pt
    },
    new vertex/.style={
      circle,fill=black,
      inner sep=0pt,minimum size=5pt
    }
  ]
    \node[original vertex,label=above:{$a$}]
      (a) at (-0.8,1.8) {};
    \node[original vertex,label=above:{$b$}]
      (b) at (0.8,1.8) {};
    \draw (a) -- node[midway,above] {$h$} (b);

    \draw[->,thick] (-0.7,1.3) -- (-2.4,0.5)
      node[midway,above left] {Split $a$};
    \draw[->,thick] (0.7,1.3) -- (2.4,0.5)
      node[midway,above right] {Split $b$};

    \node[original vertex,label=below:{$a$}]
      (aL) at (-4,0) {};
    \node[new vertex,label=below:{$z$}]
      (zL) at (-2.8,0) {};
    \node[original vertex,label=below:{$b$}]
      (bL) at (-1.6,0) {};
    \draw (aL) -- node[midway,above] {$q+1$} (zL);
    \draw (zL) -- node[midway,above] {$h$} (bL);
    \node at (-2.8,-0.9) {$\Gamma_{e,a}$};

    \node[original vertex,label=below:{$a$}]
      (aR) at (1.6,0) {};
    \node[new vertex,label=below:{$z$}]
      (zR) at (2.8,0) {};
    \node[original vertex,label=below:{$b$}]
      (bR) at (4,0) {};
    \draw (aR) -- node[midway,above] {$h$} (zR);
    \draw (zR) -- node[midway,above] {$q+1$} (bR);
    \node at (2.8,-0.9) {$\Gamma_{e,b}$};
  \end{tikzpicture}
  \caption{
    Two splittings that produce a bivalent internal vertex.
    The numbers indicate the edge ordering.
    Here $q=\#E$, and $h$ is the position of the original edge $e$ in the ordering.
    The endpoints and ordering of the edges not shown in the figure remain unchanged.
  }
  \label{fig:bivalent-vertex-splitting}
\end{figure}

When the vertex being split is internal,
the two choices of which resulting vertex is bivalent
give two terms representing isomorphic ordered graphs.
Hence their coefficients sum to $1$.
When the vertex is external,
the corresponding term already has coefficient $1$.
Moreover, each splitting that produces a bivalent internal vertex
uniquely determines the original edge $e$ and the endpoint being split.
Therefore,
\[
  R_2(\Gamma)
  =\sum_{e=\{a,b\}\in E}
    \bigl(\Gamma_{e,a}+\Gamma_{e,b}\bigr).
\]

The graphs $\Gamma_{e,a}$ and $\Gamma_{e,b}$ are the same
apart from their edge orderings,
which differ only by the transposition of $\{a,z\}$ and $\{z,b\}$.
Thus, the relation defining $\gra(m+1,n)$ with respect to edge orderings gives
$\Gamma_{e,a}=-\Gamma_{e,b}$, and hence $R_2(\Gamma)=0$.
Consequently,
\[
  D(i(\Gamma))-i(d(\Gamma))=\sum_{v\in V}\Gamma_v
  \in\gra(m+1,n).
\]

Finally, we apply $\psi$ to this equality.
Since $\Gamma_v$ is obtained by attaching a univalent internal vertex to $v$
and placing the connecting edge last in the edge ordering,
the definitions of $\psi$ and $\psi(\Gamma)\wedge Q_{m,n}$ give
\[
  \psi\left(\sum_{v\in V}\Gamma_v\right)
  =\psi(\Gamma)\wedge Q_{m,n}.
\]
It follows that
\[
  \psi(D(i(\Gamma)))-\psi(i(d(\Gamma)))
  =\psi(\Gamma)\wedge Q_{m,n},
\]
which proves the assertion.
\end{proof}
\section{Symmetric group actions on graph complexes}
In Section~\ref{section:kvlieintro}, we recalled the $\mathfrak{S}_{n+1}$-actions on $\sder_n^{\ge2}$ and $\krv_n^{\ge2}$.
In this section, we discuss symmetric group actions on the various graph complexes recalled in Section~\ref{section:graph cpx}.

Permuting the indices of the external vertex labels of $n$-graphs defines an action of the symmetric group $\mathfrak{S}_n$ on the chain complex $(\gra(n),D)$.
Similarly, $\mathfrak{S}_n$ acts on $(\hattriv(n),d)$ and $(\ICG(n), d)$.
\begin{ex}
Let $\Gamma$ be the ordered $3$-graph shown on the left, with $x=x_1$, $y=x_2$, and $z=x_3$.
The transposition $(1\,2)$ exchanges the labels $x,y$ and leaves the edge ordering unchanged:
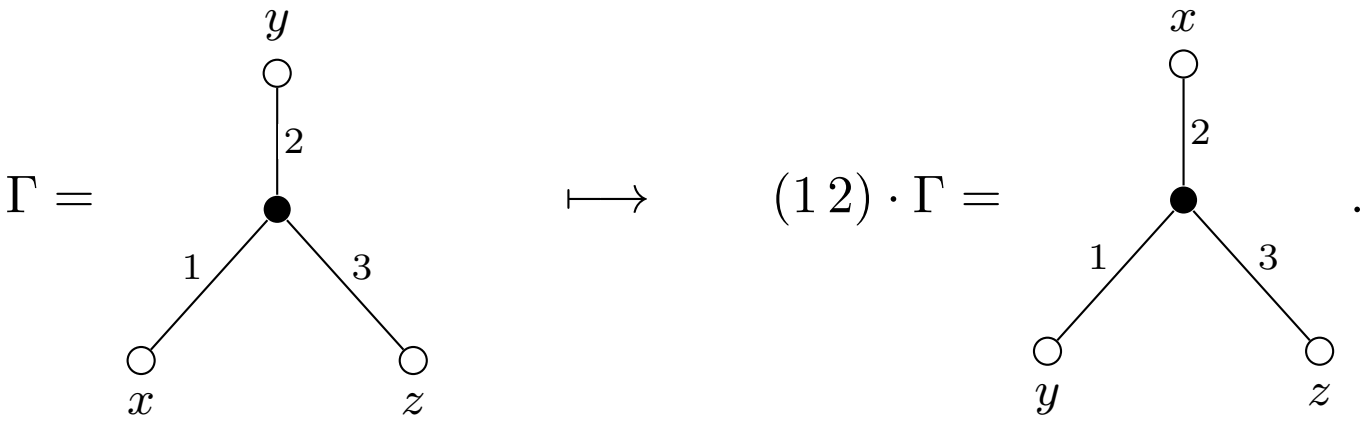
\[
  \Gamma=
\begin{tikzpicture}[baseline=(current bounding box.center),scale=1,
  every node/.style={font=\small},
  ext/.style={circle,draw,fill=white,inner sep=1.8pt},
  int/.style={circle,fill=black,inner sep=1.8pt}]
  \node[int] (v) at (0,0.5) {};
  \node[ext,label=below:{$x$}] (x) at (-0.9,-0.5) {};
  \node[ext,label=above:{$y$}] (y) at (0,1.4) {};
  \node[ext,label=below:{$z$}] (z) at (0.9,-0.5) {};
  \draw (v) -- node[midway,above left,fill=white,inner sep=1pt] {\scriptsize $1$} (x);
  \draw (v) -- node[midway,right,fill=white,inner sep=1pt] {\scriptsize $2$} (y);
  \draw (v) -- node[midway,above right,fill=white,inner sep=1pt] {\scriptsize $3$} (z);
\end{tikzpicture}
  \qquad\longmapsto\qquad
  (1\,2)\cdot\Gamma=
\begin{tikzpicture}[baseline=(current bounding box.center),scale=1,
  every node/.style={font=\small},
  ext/.style={circle,draw,fill=white,inner sep=1.8pt},
  int/.style={circle,fill=black,inner sep=1.8pt}]
  \node[int] (v) at (0,0.5) {};
  \node[ext,label=below:{$y$}] (x) at (-0.9,-0.5) {};
  \node[ext,label=above:{$x$}] (y) at (0,1.4) {};
  \node[ext,label=below:{$z$}] (z) at (0.9,-0.5) {};
  \draw (v) -- node[midway,above left,fill=white,inner sep=1pt] {\scriptsize $1$} (x);
  \draw (v) -- node[midway,right,fill=white,inner sep=1pt] {\scriptsize $2$} (y);
  \draw (v) -- node[midway,above right,fill=white,inner sep=1pt] {\scriptsize $3$} (z);
\end{tikzpicture}.
\]
After identifying vertices with the same external labels, the two edge orderings differ by exchanging the first two edges.
Consequently,
\[
  (1\,2)\cdot\Gamma=-\Gamma.
\]
\end{ex}
Since the $\mathfrak{S}_n$-action on $\ICG(n)$ preserves the internal loop number, it acts by automorphisms of the filtered chain complex.
It therefore induces an $\mathfrak{S}_n$-action on the associated spectral sequence and, in particular, on $E^{0,0}_1(n)$.
The following holds.
\begin{lem}\label{lem:varphinoS_ndouhensei}
\emph{The map $\varphi: E^{0,0}_{1}(n)\to\sder_n$ is an $\mathfrak{S}_n$-equivariant isomorphism.}
\end{lem}
\begin{proof}
Proposition~\ref{sdernnodoukei} shows that $\varphi$ is an isomorphism.
Its compatibility with the $\mathfrak{S}_n$-actions follows directly from the definition of $\varphi$ and that of the action on $\sder_n$.
\end{proof}
The following proposition also holds.
\begin{prop}\label{proposition:S_n-act on krvk and krvt}
\emph{For all $k,n\ge1$, the subspace $\krv_{n}^k\subset\sder_n$ is preserved by the $\mathfrak{S}_n$-action.
Moreover, $\krvtk\subset\sder_2$ is preserved by the $S_2$-action.}
\end{prop}
\begin{proof}
Let $u=\varphi([X_0])\in\krvnk$.
By Definition~\ref{def:felder-filtration}, there is an $X\in\ICG^0(n)$ such that
\[
 X\equiv X_0\pmod{F_1(n)},\qquad dX\equiv0\pmod{F_{k+1}(n)}.
\]
For $\sigma\in\mathfrak{S}_n$, the action preserves degree and internal loop number and commutes with $d$. Hence
\[
 \sigma X\equiv\sigma X_0\pmod{F_1(n)},\qquad
 d(\sigma X)=\sigma(dX)\equiv0\pmod{F_{k+1}(n)}.
\]
By Lemma~\ref{lem:varphinoS_ndouhensei}, $\sigma u=\sigma(\varphi([X_0]))=\varphi([\sigma X_0])\in\krvnk$.

Now let $u=\varphi([X_0])\in\krvtk$ and choose a pair
$(X,Y)\in\ICG^0(2)\times\ICG(1)$ as in Definition~\ref{def:felder-filtration}.
The transposition in $S_2$ interchanges $\delta_0$ and $\delta_2$ and fixes $\delta_1$.
Thus for every $\sigma\in S_2$ we have
\[
 \sigma X\equiv\sigma X_0\pmod{F_1(2)},\qquad
 d(\sigma X)\equiv\sigma(\delta Y)=\delta Y\pmod{F_{k+1}(2)}.
\]
The pair $(\sigma X,Y)$ therefore shows that $\sigma u=\sigma(\varphi([X_0]))=\varphi([\sigma X_0])\in\krvtk$.
\end{proof}

We next construct an involution of the complete vector space $\hatgra(n)$ corresponding to the transposition $(1\,n+1)\in \mathfrak{S}_{n+1}$.
For an $n$-graph $\Gamma=(V,E)$, write the neighborhood of the external vertex $x_1$ as
\[
N(x_1)=\{\{v_1,x_1\},\dots \{v_r,x_1\}\in E\mid v_i\in V\}.
\]
If $r\ge1$, or equivalently $N(x_1)\ne \emptyset$, this labeling identifies $N(x_1)$ with $[r]$, allowing us to regard a map $\eta: N(x_1)\to [n]$ as a map $\eta:[r]\to [n]$.
Set
\[
N_{\eta}=\{\{v_1,x_{\eta(1)}\},\dots,\{v_r,x_{\eta(r)}\}\}\subset 2^{V}.
\]
If $\eta: N(x_1)\to [n]$ satisfies the conditions
\begin{align}
  &\text{ For every $1\le i\le r$, we have $\#\{v_i,x_{\eta(i)}\}=2$,}\label{con:eta1}\\
  &\quad (E\setminus N(x_1))\cap N_{\eta}=\emptyset
  \quad\text{and}\quad \#N_{\eta}=r,\label{con:eta2}
\end{align}
define the $n$-graph $\Gamma_{\eta}$ by
$$\Gamma_{\eta}:=(V,(E\setminus N(x_1))\sqcup N_{\eta})\in\hatgra(n).$$
If $\eta$ satisfies conditions $(\ref{con:eta1})$ and $(\ref{con:eta2})$, then $\eta$ is said to be \emph{admissible}.
The edge ordering of $\Gamma_{\eta}$ is induced by that of $\Gamma$ via the bijection that fixes each edge in $E\setminus N(x_1)$ and sends $\{v_i,x_1\}$ to $\{v_i,x_{\eta(i)}\}$.
If $\eta$ does not satisfy these conditions, set $\Gamma_{\eta}:=0\in\hatgra(n)$.
\begin{rem}
  Condition~\eqref{con:eta1} excludes self-loops.
  In condition~\eqref{con:eta2}, the equality $(E\setminus N(x_1))\cap N_{\eta}=\emptyset$ prevents a reattached edge from coinciding with an unchanged edge, while $\#N_{\eta}=r$ prevents distinct reattached edges from coinciding with one another.
  Together, these conditions ensure that $\Gamma_{\eta}$ has neither self-loops nor double edges and that its edge ordering is well defined.
\end{rem}
\begin{dfn}
We define 
\[
\theta(\Gamma):=(-1)^{\#N(x_1)}\sum_{\eta}\Gamma_{\eta}\in\hatgra(n).
\]
Here the sum runs over all maps $\eta:N(x_1)\to[n]$.
\end{dfn}

Thus, $\theta(\Gamma)$ is obtained by reattaching the endpoint at $x_1$ of each edge incident to $x_1$ to an external vertex, summing over all possible choices, and multiplying the result by $(-1)^{\#N(x_1)}$.
It is immediate from the definition that $\theta(\Gamma)$ is independent of the labeling of $N(x_1)$.
If $r=0$, or equivalently $N(x_1)=\emptyset$, define
$$\theta(\Gamma):=\Gamma.$$
\begin{ex}
  Let $x=x_1$, $y=x_2$, and $z=x_3$.
Consider the $3$-graph consisting of one edge joining $x$ to $y$, with $z$ isolated.
The definition of $\theta$ gives
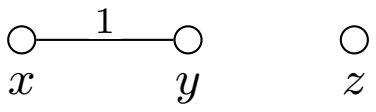
\[
  \theta\left(
\begin{tikzpicture}[baseline=(current bounding box.center),scale=1,
  every node/.style={font=\small},
  ext/.style={circle,draw,fill=white,inner sep=1.8pt},
  int/.style={circle,fill=black,inner sep=1.8pt}]
  \node[ext,label=below:{$x$}] (x) at (0,0) {};
  \node[ext,label=below:{$y$}] (y) at (1.1,0) {};
  \node[ext,label=below:{$z$}] (z) at (2.2,0) {};
  \draw (x) -- node[midway,above,fill=white,inner sep=1pt] {\scriptsize $1$} (y);
\end{tikzpicture}
  \right)
  =-
\left(
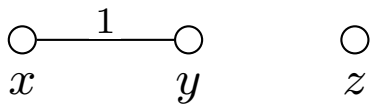
\begin{tikzpicture}[baseline=(current bounding box.center),scale=1,
  every node/.style={font=\small},
  ext/.style={circle,draw,fill=white,inner sep=1.8pt},
  int/.style={circle,fill=black,inner sep=1.8pt}]
  \node[ext,label=below:{$x$}] (x) at (0,0) {};
  \node[ext,label=below:{$y$}] (y) at (1.1,0) {};
  \node[ext,label=below:{$z$}] (z) at (2.2,0) {};
  \draw (x) -- node[midway,above,fill=white,inner sep=1pt] {\scriptsize $1$} (y);
\end{tikzpicture}\right)
  -
\left(
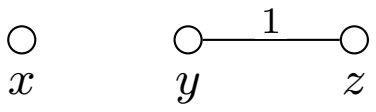
\begin{tikzpicture}[baseline=(current bounding box.center),scale=1,
  every node/.style={font=\small},
  ext/.style={circle,draw,fill=white,inner sep=1.8pt},
  int/.style={circle,fill=black,inner sep=1.8pt}]
  \node[ext,label=below:{$x$}] (x) at (0,0) {};
  \node[ext,label=below:{$y$}] (y) at (1.1,0) {};
  \node[ext,label=below:{$z$}] (z) at (2.2,0) {};
  \draw (y) -- node[midway,above,fill=white,inner sep=1pt] {\scriptsize $1$} (z);
\end{tikzpicture}\right).
\]
Indeed, the endpoint at $x$ may be reattached to $x$, $y$, or $z$.
Reattaching it to $y$ creates a self-loop and contributes zero.
The other two choices give the displayed graphs, both with coefficient $-1$ because $\#N(x)=1$.
\end{ex}
 Since $\theta$ preserves graph weight, extending it linearly defines a continuous linear map $\theta:\hatgra(n)\to\hatgra(n)$.
\begin{lem}\label{thetahainvolution}
\emph{The map $\theta$ is an involution of the complete vector space $\hatgra(n)$.
In other words, $\theta^2$ is the identity map.}
\end{lem}
\begin{proof}
Since $\theta:\hatgra(n)\to \hatgra(n)$ is continuous, it suffices to show that, for each $m\ge 0$, its restriction
$\theta:\gra(m,n)\to\gra(m,n)$ is an involution.
Using Lemma~\ref{lem:gaisekidaisuutonodoukei}, we work on $\Lambda_{m,n}$.
First, define a $\KK$-algebra endomorphism $\theta': \wvmn\to\wvmn$ by specifying its values on the generators as follows:
\begin{align*}
  \theta'(e_{i,j})
  &:=e_{i,j}
  &&(1\le i\ne j\le m),\\
  \theta'(e_{i,\bar k})
  &:=e_{i,\bar k}
  &&(1\le i\le m,\ 2\le k\le n),\\
  \theta'(e_{\bar k,\bar l})
  &:=e_{\bar k,\bar l}
  &&(2\le k\ne l\le n),\\
  \theta'(e_{i,\bar 1})
  &:=-\sum_{r=1}^{n}e_{i,\bar r}
  &&(1\le i\le m),\\
  \theta'(e_{\bar k,\bar1})
  &:=-\sum_{r=1}^{n}e_{\bar k,\bar r}
  &&(2\le k\le n).
\end{align*}
A direct calculation shows that $(\theta')^2$ is the identity map.
Moreover, $\theta'$ commutes with the $\mathfrak{S}_{m}$-action by definition and therefore induces a linear isomorphism
\[
  \widetilde\theta:\Lambda_{m,n}\to\Lambda_{m,n}.
\]
The definition of the isomorphism $\psi$ in Lemma~\ref{lem:gaisekidaisuutonodoukei}, together with the definitions of $\theta'$ and $\theta$, shows that the diagram
\[
  \begin{tikzpicture}[baseline=(current bounding box.center)]
		\begin{scope}[decoration={
				markings,
				mark=at position 1.0 with {\arrow{>}}}
			] 
			\node (10) at (0,0) {$\gra(m,n)$};
			\node (tr) at (3,2) {$\Lambda_{m,n}$};
			\node (00) at (0,2){$\gra(m,n)$};
			\node (sder) at (3,0){$\Lambda_{m,n}$};
			\draw[postaction=decorate] (00)   -- node[midway,above] {$\psi$} (tr);
\draw[postaction=decorate] (00)   -- node[midway,left]  {$\theta$} (10);
\draw[postaction=decorate] (tr) -- node[midway,right] {$\widetilde\theta$} (sder);
\draw[postaction=decorate] (10)   -- node[midway,above] {$\psi$} (sder);
		\end{scope}
	\end{tikzpicture}
\]
commutes.
Since $(\theta')^2$ is the identity map, we have $(\widetilde\theta)^2=\text{id}$.
Hence
\[
  \theta^2=(\psi^{-1}\circ\widetilde\theta\circ\psi)^2=\text{id}.
\]
\end{proof}
External reattachment preserves all internal valences. If $\Gamma$ is admissible, every nonzero graph appearing in $\theta(\Gamma)$ is also admissible.
Likewise, if $\Gamma$ is internally connected, every nonzero graph appearing in $\theta(\Gamma)$ is internally connected.
Thus, restriction gives involutions of the complete vector spaces $\hattriv(n)$ and $\ICG(n)$.

By definition, $\theta$ preserves the internal loop number.
For $(p,q)\in\ZZ^2$, the induced involution $\theta:\gr_p\ICG^{q}(n)\to\gr_{p}\ICG^q(n)$ satisfies the following.
\begin{prop}\label{compatibilityoftheta}
\emph{For every $p\ge0$, the map $\theta$ is an involution of the chain complex $(\gr_{p}\ICG(n),d_0)$.
In other words, $\theta\circ d_0=d_0\circ \theta$.
Moreover, the diagram
\[
   \begin{tikzpicture}[baseline=(current bounding box.center)]
		\begin{scope}[decoration={
				markings,
				mark=at position 1.0 with {\arrow{>}}}
			] 
			\node (10) at (0,0) {$\gr_{0}\ICG^0(n)$};
			\node (tr) at (3,0) {$\sder_n$};
			\node (00) at (0,2){$\gr_{0}\ICG^0(n)$};
			\node (sder) at (3,2){$\sder_n$};
			\draw[postaction=decorate] (00)   -- node[midway,above] {$\varphi$} (sder);
\draw[postaction=decorate] (00)   -- node[midway,left]  {$\theta$} (10);
\draw[postaction=decorate] (sder) -- node[midway,right] {$\theta$} (tr);
\draw[postaction=decorate] (10)   -- node[midway,above] {$\varphi$} (tr);
		\end{scope}
	\end{tikzpicture}
\]
commutes, where $\theta$ on the right is the involution of $\sder_n$ defined by~(\ref{eq:theta-sder}).}
\end{prop}

We begin with some preparations for the proof of Proposition~\ref{compatibilityoftheta}.
Let $(T=(V,E),r,\varepsilon)$ be an ordered trivalent tree rooted at $r\in V$, with each leaf labeled by one of $x_1,\dots,x_n$.
Let $H_T$ be the set of leaves of $T$ labeled $x_1$.
For a map
\[
  \eta:H_T\to[n],
\]
let $(T_{\eta},r,\varepsilon)$ be the ordered labeled trivalent tree obtained by replacing the label $x_1$ of each $l\in H_T$ with $x_{\eta(l)}$.
The root and the edge ordering are unchanged.
Let $\mathscr{M}(T)$ be the set of all maps from $H_T$ to $[n]$.
If $H_T=\emptyset$, this set consists of the unique empty map, for which $T_{\eta}=T$.

Recall that $s$ is the automorphism of $\lie_n$ defined by
\[
  s(x_1)=x_{n+1}=-(x_1+\cdots+x_n),\qquad
  s(x_i)=x_i\quad(2\le i\le n).
\]
The following holds.
\begin{lem}\label{lem:dainyusousa}
\emph{For an ordered trivalent tree $(T,r,\varepsilon)$ whose leaves are labeled by $x_1,\dots,x_n$, let
\[
  f_T(x_1,\dots,x_n):=L(T,r,\varepsilon)
\]
be the corresponding element of $\lie_n$.
Then
\begin{equation}\label{eq:xn+1nodainyuu}
  s(f_T(x_1,x_2,\dots,x_n))
  =
  (-1)^{\#H_T}
  \sum_{\eta\in\mathscr{M}(T)}
  L(T_{\eta},r,\varepsilon).
\end{equation}
Here $L(T,r,\varepsilon)$ denotes the Lie polynomial associated with the ordered rooted trivalent tree $(T,r,\varepsilon)$, as defined in Appendix~\ref{appendix:The spectral sequence and special derivations}.
}
\end{lem}
\begin{proof}
By the recursive definition~\eqref{eq:rooted-tree-lie-word},
$L(T,r,\varepsilon)$ is an iterated Lie bracket in the labels of the leaves, with each leaf contributing exactly one occurrence of its label.
The signs depend only on the edge ordering and are unchanged by relabeling.
Since $s$ preserves the Lie bracket, $s(L(T,r,\varepsilon))$ is obtained by replacing the label $x_1$ at each leaf in $H_T$ by $-(x_1+\cdots+x_n)$.
Expanding by the bilinearity of the Lie bracket amounts to choosing one label $x_{\eta(l)}$ for each leaf $l\in H_T$.
These choices are indexed by the maps $\eta:H_T\to[n]$, and the corresponding term is
$(-1)^{\#H_T}L(T_\eta,r,\varepsilon)$.
Summing over all such maps gives~\eqref{eq:xn+1nodainyuu}.
If $H_T=\emptyset$, the sum consists of the single term corresponding to the empty map, and the same identity holds.
\end{proof}
\begin{proof}[Proof of Proposition~\ref{compatibilityoftheta}]
We first show that $\theta$ commutes with $d_0$.
The operator $\theta$ reattaches the endpoints at $x_1$ to external vertices and sums over all choices with the sign $(-1)^{\#N(x_1)}$.
An internal vertex splitting redistributes the internal endpoints, so the two operations commute: in the exterior algebra, the external-label substitution commutes with each $s_i$ on generators and fixes the new edge $e_{i,m+1}$.
Reattachment preserves internal valences, so it also commutes with the valence projection.
Since $d_0$ is the sum of the projected internal vertex splittings with coefficient $1/2$, we obtain $\theta d_0=d_0\theta$.
For the commutativity of the diagram, linearity and continuity reduce the proof to
\[
  \varphi(\theta(\Gamma))=\theta(\varphi(\Gamma))
\]
for a single graph $\Gamma\in\gr_0\ICG^0(n)$.

If $\Gamma$ has no internal vertices, it consists of a single edge and isolated external vertices.
When neither endpoint is $x_1$, both actions leave $\Gamma$ and its associated derivation unchanged.
For an edge joining $x_1$ to $x_j$, the graph involution gives the negative sum of the edges joining $x_j$ to $x_a$, for $a\ne j$.
Its associated derivation has components
\[
  a_i=-x_j\quad(i\ne j),\qquad
  a_j=-\sum_{a\ne j}x_a.
\]
Formula~\eqref{eq:theta-sder} gives the same components except for an additional term $-2x_j$ in the $j$-th component, which disappears upon normalization.
Thus, the identity holds in this case.

Suppose that $\Gamma$ has internal vertices.
Its interior
$T:=\Gamma_{\text{int}}$ is a tree whose vertices are univalent or trivalent.
Choosing a univalent vertex $r$ as the root gives a trivalent tree $(T,r)$.
Let $H_i$ be the set of univalent vertices labeled $x_i$, and put
\[
  H:=H_1,\qquad h:=\#H,\qquad
  \Gamma_i=\sum_{r\in H_i}L(T,r).
\]
If $H=\emptyset$, then $\theta(\Gamma)=\Gamma$, $\Gamma_1=0$, and
$s(\Gamma_i)=\Gamma_i$ for every $i$, proving the identity.
Assume henceforth that $h>0$.

For every map $\eta:H\to[n]$, let $T_\eta$ be obtained by relabeling each $r\in H$ by $x_{\eta(r)}$, and define
\[
  R_i(T_\eta):=
  \sum_{\substack{r\text{ a univalent vertex of }T_\eta\\
                  r\text{ labeled }x_i}}
  L(T_\eta,r).
\]
We claim that nonadmissible relabelings contribute zero.
Indeed, internal connectedness and the presence of internal vertices exclude edges joining two external vertices.
Thus, relabeling cannot create a self-loop, and a double edge occurs precisely when two univalent vertices $a,b$ with the same label $x_j$ are adjacent to the same trivalent vertex $v$.

For a root other than $a,b$, the associated Lie monomial contains the bracket $[x_j,x_j]$ and vanishes.
For the roots $a,b$, order their incident edges first, in that order, followed by all remaining edges.
Removing $a,b$ and their incident edges gives a trivalent tree rooted at $v$; let $u$ be its Lie monomial with the induced edge ordering.
The recursive definition gives
\[
  L(T_\eta,a)=[x_j,u],
  \qquad
  L(T_\eta,b)=-[x_j,u].
\]
Any change of edge ordering multiplies both expressions by the same sign.
Their contributions to $R_j(T_\eta)$ therefore cancel, so
\[
  R_i(T_\eta)=0\qquad(1\le i\le n)
\]
for every nonadmissible relabeling.
For an admissible relabeling, $R_i(T_\eta)=(\Gamma_\eta)_i$.
Consequently,
\[
  \varphi(\theta(\Gamma))
  =(-1)^h\sum_{\eta:H\to[n]}
    \bigl(R_1(T_\eta),\dots,R_n(T_\eta)\bigr).
\]

For $i>1$ and $r\in H_i$, the leaves of $(T,r)$ labeled $x_1$ form the set $H$.
Lemma~\ref{lem:dainyusousa} therefore gives
\[
  s(\Gamma_i)
  =(-1)^h\sum_{\eta:H\to[n]}
    \sum_{r\in H_i}L(T_\eta,r).
\]
For $r\in H$, the corresponding set is $H\setminus\{r\}$.
Fix $1\le j\le n$.
Each map $H\setminus\{r\}\to[n]$ extends uniquely to
$\eta:H\to[n]$ with $\eta(r)=j$.
Since the root label does not affect the Lie monomial, the same lemma gives
\[
  s(\Gamma_1)
  =(-1)^{h-1}\sum_{\eta:H\to[n]}
    \sum_{\substack{r\in H\\\eta(r)=j}}L(T_\eta,r).
\]
This also covers $h=1$, using the unique map from the empty set.

The univalent vertices of $T_\eta$ labeled $x_i$ are the original vertices in $H_i$ together with the relabeled vertices in $H$ when $i>1$, and only the latter when $i=1$.
Thus,
\begin{align*}
  R_i(T_\eta)
  &=\sum_{r\in H_i}L(T_\eta,r)
    +\sum_{\substack{r\in H\\\eta(r)=i}}L(T_\eta,r)
    &&(2\le i\le n),\\
  R_1(T_\eta)
  &=\sum_{\substack{r\in H\\\eta(r)=1}}L(T_\eta,r).
\end{align*}
Combining these formulas yields
\begin{align*}
  (-1)^h\sum_{\eta:H\to[n]}R_i(T_\eta)
  &=s(\Gamma_i)-s(\Gamma_1)
    &&(2\le i\le n),\\
  (-1)^h\sum_{\eta:H\to[n]}R_1(T_\eta)
  &=-s(\Gamma_1).
\end{align*}
Therefore,
\[
  \varphi(\theta(\Gamma))
  =\bigl(-s(\Gamma_1),s(\Gamma_2-\Gamma_1),
         \dots,s(\Gamma_n-\Gamma_1)\bigr)
  =\theta(\varphi(\Gamma)),
\]
as required.
\end{proof}

However, $\theta$ is not an involution of the chain complex $(\ICG(n),d)$.
In the next section, we therefore construct an involution of $(\ICG(n),d)$ that agrees with $\theta$ on $\gr_{0}\ICG^0(n)$ by correcting $\theta$ with maps that increase the internal loop number.
\section{Proof of Theorem~\ref{thm:main}}\label{section:mainthm1noshoumei}
In this section, we prove Theorem~\ref{thm:main}$(1)$.
We first correct $\theta$ to construct an involution of the chain complex $(\ICG(n),d)$.

Throughout, let $m\ge 0, n\ge1$.
We begin by constructing a correction of $\widetilde\theta$ on $\Lambda_{m,n}$.
Define a $\KK$-algebra automorphism $\Theta'$ of $\bigwedge V_{m,n}$ by specifying its values on the generators as follows:
\begin{align*}
  \Theta'(e_{i,j})
  &:=e_{i,j}
  &&(1\le i\ne j\le m),\\
  \Theta'(e_{i,\bar k})
  &:=e_{i,\bar k}
  &&(1\le i\le m,\ 2\le k\le n),\\
  \Theta'(e_{\bar k,\bar l})
  &:=e_{\bar k,\bar l}
  &&(2\le k\ne l\le n),\\
  \Theta'(e_{i,\bar 1})
  &:=-\sum_{r=1}^{n}e_{i,\bar r}-\sum_{l=1}^{m}e_{i,l}
  &&(1\le i\le m),\\
  \Theta'(e_{\bar k,\bar1})
  &:=-\sum_{r=1}^{n}e_{\bar k,\bar r}-\sum_{l=1}^{m}e_{l,\bar k}
  &&(2\le k\le n).
\end{align*}
It is immediate from the definition that $(\Theta')^2$ is the identity map.
Moreover, $\Theta'$ commutes with the $\mathfrak{S}_{m}$-action and therefore induces an involution
\[
  \widetilde\Theta:\Lambda_{m,n}\to\Lambda_{m,n}.
\]
\begin{dfn}\label{dfn:Theta}
  Define the involution $\widehat\Theta$ on $\gra(m,n)$ by $\widehat\Theta:=\psi^{-1}\circ\widetilde\Theta\circ\psi$. 
Taking the direct sum over $m$ and extending by continuity (the weight is preserved), we obtain $\wT:\hatgra(n)\to\hatgra(n)$.
Let $i_C:\ICG(n)\hookrightarrow\hatgra(n)$ be the canonical inclusion and let $\pi_C:\hatgra(n)\to\ICG(n)$ be the projection retaining the internally connected admissible graphs.
Using these maps, define
\[
\begin{aligned}
\Theta&:=\pi_C\circ\wT\circ i_C &&:\ICG(n)\to\ICG(n).
\end{aligned}
\]
\end{dfn}

Thus, $\wT(\Gamma)$ is obtained by reattaching the endpoint at $x_1$ of each edge in $N(x_1)$ to any vertex of $\Gamma$, summing over all choices that produce neither self-loops nor double edges, and multiplying the result by $(-1)^{\#N(x_1)}$.

\begin{rem}
   For the involution $\widehat\Theta:\hatgra(1)\to\hatgra(1)$, a closely related construction has already been used in \cite{TW} to define an isomorphism between other graph complexes.
\end{rem}

The following holds.
\begin{prop}\label{prop:dtoThetanokakansei}
\emph{The map $\Theta$ is an involution of the chain complex $(\ICG(n),d)$.
In other words, $\Theta$ is an involution on the complete vector space $\ICG(n)$
and commutes with the differential $d$.}
\end{prop}
We first establish a lemma needed for the proof.
To clarify the discussion, we denote the involution on $\wvmn$ by $\Theta'_{m}$.
We also regard $\wvmn\subset\bigwedge V_{m+1,n}$ via the natural embedding $\wvmn\hookrightarrow\bigwedge V_{m+1,n}$.
\begin{lem}\label{lem:bunretsutoTheta}
\emph{For every $\omega\in\wvmn$, the following identities hold}:
  \begin{itemize}
    \item[(1)] \emph{$\Theta'_{m+1}(S_{i}(\omega))=S_i(\Theta'_m(\omega))$ for $1\le i\le m$},
    \item[(2)]\emph{$\Theta'_{m+1}(S_{\bar k}(\omega))=S_{\bar k}(\Theta'_m(\omega))$ for $1<k\le n$,}
    \item[(3)] \emph{$\Theta'_{m+1}(S_{\bar1}(\omega))=-\Theta'_{m}(\omega)\wedge Q_{m,n}$,}
    \item[(4)] \emph{$s_{\bar 1}(\Theta'_{m}(\omega))=\Theta'_{m+1}(\omega)$.}
  \end{itemize}
\end{lem}
\begin{proof}
We first prove $(1)$.
Fix $1\le i\le m$.
Since $\Theta'_{m+1}(e_{m+1,i})=e_{m+1,i}$, we have
\[
  \Theta'_{m+1}(S_i(\omega))
  =\Theta'_{m+1}(s_i(\omega))\wedge e_{m+1,i}.
\]
It therefore suffices to show that
\[
  \bigl(\Theta'_{m+1}(s_i(\omega))
  -s_i(\Theta'_m(\omega))\bigr)\wedge e_{m+1,i}=0.
\]

Both $\Theta'_{m+1}\circ s_i$ and $s_i\circ\Theta'_m$ are $\KK$-algebra homomorphisms.
We compare their values on the generators.
For $e_{i,\bar1}$, using $e_{i,i}=0$, we obtain
\begin{align*}
  s_i(\Theta'_m(e_{i,\bar1}))
  &=s_i\left(
    -\sum_{r=1}^{n}e_{i,\bar r}
    -\sum_{l=1}^{m}e_{i,l}
  \right)\\
  &=-\sum_{r=1}^{n}e_{i,\bar r}
    -\sum_{l=1}^{m}e_{i,l}
    -Q_{m,n}+e_{i,m+1},
\end{align*}
whereas
\begin{align*}
  \Theta'_{m+1}(s_i(e_{i,\bar1}))
  &=\Theta'_{m+1}(e_{i,\bar1}+e_{m+1,\bar1})\\
  &=-\sum_{r=1}^{n}e_{i,\bar r}
    -\sum_{l=1}^{m}e_{i,l}
    -Q_{m,n}-e_{i,m+1}.
\end{align*}
Subtracting the former expression from the latter gives $-2e_{i,m+1}$.

For $1\le j\le m$ with $j\ne i$, we have
\begin{align*}
  \Theta'_{m+1}(s_i(e_{j,\bar1}))
  &=-\sum_{r=1}^{n}e_{j,\bar r}
    -\sum_{l=1}^{m}e_{j,l}
    -e_{j,m+1}\\
  &=s_i(\Theta'_m(e_{j,\bar1})).
\end{align*}
For $2\le k\le n$, we similarly obtain
\begin{align*}
  \Theta'_{m+1}(s_i(e_{\bar k,\bar1}))
  &=-\sum_{r=1}^{n}e_{\bar k,\bar r}
    -\sum_{l=1}^{m}e_{l,\bar k}
    -e_{m+1,\bar k}\\
  &=s_i(\Theta'_m(e_{\bar k,\bar1})).
\end{align*}
Every remaining generator has no endpoint labeled $\bar1$, and its image under $s_i$ also has no such endpoint.
Hence the two compositions agree on every remaining generator.

Consequently, the compositions agree modulo the ideal $(e_{m+1,i})$ of $\bigwedge V_{m+1,n}$ generated by $e_{m+1,i}$.
For every $\omega\in\wvmn$, we therefore have
\[
  \Theta'_{m+1}(s_i(\omega))
  -s_i(\Theta'_m(\omega))
  \in(e_{m+1,i}).
\]
Since every element of this ideal vanishes upon exterior multiplication by $e_{m+1,i}$, identity $(1)$ follows.

We next prove $(2)$.
Fix $2\le k\le n$.
Since $\Theta'_{m+1}(e_{m+1,\bar k})=e_{m+1,\bar k}$, it suffices to compare
$\Theta'_{m+1}\circ s_{\bar k}$ and $s_{\bar k}\circ\Theta'_m$
modulo the ideal generated by $e_{m+1,\bar k}$.
For $e_{\bar k,\bar1}$, we have
\begin{align*}
  s_{\bar k}(\Theta'_m(e_{\bar k,\bar1}))
  &=-\sum_{r=1}^{n}e_{\bar k,\bar r}
    -\sum_{l=1}^{m}e_{l,\bar k}
    -Q_{m,n}+e_{m+1,\bar k},
\end{align*}
whereas
\begin{align*}
  \Theta'_{m+1}(s_{\bar k}(e_{\bar k,\bar1}))
  &=\Theta'_{m+1}(e_{\bar k,\bar1}+e_{m+1,\bar1})\\
  &=-\sum_{r=1}^{n}e_{\bar k,\bar r}
    -\sum_{l=1}^{m}e_{l,\bar k}
    -Q_{m,n}-e_{m+1,\bar k}.
\end{align*}
Subtracting the former expression from the latter gives $-2e_{m+1,\bar k}$.

For $1\le i\le m$, we have
\begin{align*}
  \Theta'_{m+1}(s_{\bar k}(e_{i,\bar1}))
  &=-\sum_{r=1}^{n}e_{i,\bar r}
    -\sum_{l=1}^{m}e_{i,l}
    -e_{i,m+1}\\
  &=s_{\bar k}(\Theta'_m(e_{i,\bar1})).
\end{align*}
For $2\le h\le n$ with $h\ne k$, we obtain
\begin{align*}
  \Theta'_{m+1}(s_{\bar k}(e_{\bar h,\bar1}))
  &=-\sum_{r=1}^{n}e_{\bar h,\bar r}
    -\sum_{l=1}^{m}e_{l,\bar h}
    -e_{m+1,\bar h}\\
  &=s_{\bar k}(\Theta'_m(e_{\bar h,\bar1})).
\end{align*}
The two compositions also agree on every generator having no endpoint labeled $\bar1$, since its image under $s_{\bar k}$ has no such endpoint.
Thus, for every $\omega\in\wvmn$,
\[
  \Theta'_{m+1}(s_{\bar k}(\omega))
  -s_{\bar k}(\Theta'_m(\omega))
  \in(e_{m+1,\bar k}).
\]
Taking the wedge product with $e_{m+1,\bar k}$ on the right proves $(2)$.

We next prove $(3)$.
We first establish
\[
  \Theta'_{m+1}(s_{\bar1}(\omega))=\Theta'_m(\omega).
\]
Since both sides define $\KK$-algebra homomorphisms on $\wvmn$, it suffices to check this identity on the generators.
For $1\le i\le m$, we have
\begin{align*}
  \Theta'_{m+1}(s_{\bar1}(e_{i,\bar1}))
  &=\Theta'_{m+1}(e_{i,\bar1}+e_{i,m+1})\\
  &=-\sum_{r=1}^{n}e_{i,\bar r}
    -\sum_{l=1}^{m+1}e_{i,l}
    +e_{i,m+1}\\
  &=\Theta'_m(e_{i,\bar1}).
\end{align*}
For $2\le k\le n$, we likewise obtain
\begin{align*}
  \Theta'_{m+1}(s_{\bar1}(e_{\bar k,\bar1}))
  &=\Theta'_{m+1}(e_{\bar k,\bar1}+e_{m+1,\bar k})\\
  &=-\sum_{r=1}^{n}e_{\bar k,\bar r}
    -\sum_{l=1}^{m+1}e_{l,\bar k}
    +e_{m+1,\bar k}\\
  &=\Theta'_m(e_{\bar k,\bar1}).
\end{align*}
All remaining generators are fixed by both $s_{\bar1}$ and the relevant involutions.
The identity therefore holds for every $\omega\in\wvmn$.
Since
\[
  \Theta'_{m+1}(e_{m+1,\bar1})=-Q_{m,n},
\]
we conclude that
\begin{align*}
  \Theta'_{m+1}(S_{\bar1}(\omega))
  &=\Theta'_{m+1}(s_{\bar1}(\omega)\wedge e_{m+1,\bar1})\\
  &=-\Theta'_{m+1}(s_{\bar1}(\omega))\wedge Q_{m,n}\\
  &=-\Theta'_m(\omega)\wedge Q_{m,n}.
\end{align*}
This proves $(3)$.

Finally, we prove $(4)$.
Again, it suffices to verify the identity on the generators.
For $1\le i\le m$, we have
\begin{align*}
  s_{\bar1}(\Theta'_m(e_{i,\bar1}))
  &=s_{\bar1}\left(
    -\sum_{r=1}^{n}e_{i,\bar r}
    -\sum_{l=1}^{m}e_{i,l}
  \right)\\
  &=-\sum_{r=1}^{n}e_{i,\bar r}
    -\sum_{l=1}^{m}e_{i,l}
    -e_{i,m+1}\\
  &=\Theta'_{m+1}(e_{i,\bar1}).
\end{align*}
For $2\le k\le n$, we similarly obtain
\begin{align*}
  s_{\bar1}(\Theta'_m(e_{\bar k,\bar1}))
  &=s_{\bar1}\left(
    -\sum_{r=1}^{n}e_{\bar k,\bar r}
    -\sum_{l=1}^{m}e_{l,\bar k}
  \right)\\
  &=-\sum_{r=1}^{n}e_{\bar k,\bar r}
    -\sum_{l=1}^{m}e_{l,\bar k}
    -e_{m+1,\bar k}\\
  &=\Theta'_{m+1}(e_{\bar k,\bar1}).
\end{align*}
Every remaining generator is fixed by $\Theta'_m$, $s_{\bar1}$, and $\Theta'_{m+1}$.
Thus, $(4)$ holds for every $\omega\in\wvmn$.
\end{proof}

Let $\ICG(n)_{\mathrm{int}}$ denote the subcomplex of $\ICG(n)$ consisting of graphs with at least one internal vertex.
Let $\hatIt(n)\subset\hatgra(n)$ be the closed subspace spanned by all internally connected graphs with at least one internal vertex satisfying the trivalence condition (cf. Definition~\ref{dfn:adm.graph.}).
By definition, we have $\ICG(n)_{\mathrm{int}}\subset\hatIt(n)$. Write $i_t:\ICG(n)_{\mathrm{int}}\hookrightarrow\hatIt(n)$ for the natural inclusion.
Since the differential $d$ on $\hattriv(n)$ preserves internal connectedness, $(\hatIt(n),d)$ is a subcomplex of $(\hattriv(n),d)$.
Recall that $\wT(\Gamma)$ is the signed sum over all ways of reattaching the endpoints at $x_1$ of the edges incident to $x_1$. If $\Gamma$ is internally connected, each resulting nonzero term is internally connected, and no internal valence decreases. Since $\wT$ is an involution, it therefore restricts to a linear isomorphism
\[
\wT:\hatIt(n)\to\hatIt(n).
\]
\begin{lem}\label{lemma:hojonokuukantobibunnnocompatibility}
  \emph{The natural projection
  $\pi_{t}:\hatIt(n)\to\ICG(n)_{\mathrm{int}}$
  is a chain map.
  Moreover, setting $W:=\ker\pi_{t}$, we have $\wT(W)\subset W$}.
\end{lem}

\begin{proof}
  To prove the first assertion, it suffices to show that $d(W)\subset W$ with respect to the direct sum decomposition
  \[
  \hatIt(n)=\ICG(n)_{\mathrm{int}}\oplus W
  \]
  induced by $\pi_{t}$.
  An $n$-graph $\Gamma$ belongs to $W$ if and only if it has an internal vertex $v$ that is not connected to any external vertex by a path.
  By internal connectedness, this is equivalent to the absence of edges incident to both an internal vertex and an external vertex.
  Since vertex splitting cannot create a new path connecting $v$ to an external vertex, we obtain $d(W)\subset W$.

  Similarly, if every edge of $\Gamma$ joins two internal vertices, then $\wT(\Gamma)=\Gamma\in W$ by definition.
\end{proof}

We now give the proof of Proposition~\ref{prop:dtoThetanokakansei}.

\begin{proof}[Proof of Proposition~\ref{prop:dtoThetanokakansei}]
Suppose first that $\Gamma\in\ICG(n)$ has no internal vertices.
By Remark~\ref{naibuchoutennganain-graph}, $\Gamma$ consists of a single edge joining two external vertices.
In this case, a direct computation shows that $\Theta^2(\Gamma)=\Gamma$ and
\[
d(\Theta(\Gamma))=\Theta (d(\Gamma))=0.
\]
Hence, it remains to consider $\ICG(n)_{\mathrm{int}}$.

We first show that $\Theta^2=\id_{\ICG(n)_{\mathrm{int}}}$.
On $\ICG(n)_{\mathrm{int}}$ we have $\Theta=\pi_{t}\wT i_t  $.
By Lemma~\ref{lemma:hojonokuukantobibunnnocompatibility}, $\wT $ preserves $W=\ker\pi_{t}$.
Since $(1-i_{t}\pi_{t})(\hatIt(n))\subset W$, we have
$\pi_{t}\wT  i_{t}\pi_{t}=\pi_{t}\wT $.
It follows that
\[
 \Theta^2=\pi_{t}\wT  i_{t}\pi_{t}\wT  i_{t}
 =\pi_{t}\wT ^2i_{t}=\pi_{t} i_{t}=\id_{\ICG(n)_{\mathrm{int}}}.
\]

Next, we show that $\Theta$ is a chain map on $\ICG(n)_{\mathrm{int}}$. 
For $\omega\in\wvmn$, define
\[
d'(\omega):=D'(\omega)-\omega\wedge Q_{m,n}.
\]
By Lemma~\ref{lem:gaisekidaisuutonodoukei} and Proposition~\ref{prop:dtoD}, it suffices to prove
\begin{equation}\label{eq:Theta'to d'nokakansei}
\Theta'_{m+1}(d'(\omega))=d'(\Theta'_m(\omega))
\end{equation}
to conclude that $\wT:\hatIt(n)\to\hatIt(n)$ is a chain map.

Moreover, since $\pi_{t}$ is a chain map by Lemma~\ref{lemma:hojonokuukantobibunnnocompatibility}, if $\wT$ is a chain map, then
\[
d\Theta=d\pi_{t}\wT i_{t}
=\pi_{t}d\wT i_{t}
=\pi_{t}\wT di_{t}
=\Theta d.
\]
Therefore, $\Theta$ is also a chain map.
Hence, it remains to prove~\eqref{eq:Theta'to d'nokakansei}.

We compute
\begin{align*}
  \Theta'_{m+1}(d'(\omega))
  &=\Theta'_{m+1}(D'(\omega))
    -\Theta'_{m+1}(\omega\wedge Q_{m,n})\\
  &=\Theta'_{m+1}(D'(\omega))
    -\Theta'_{m+1}(\omega)\wedge\Theta'_{m+1}(Q_{m,n})\\
  &=\frac{1}{2}\sum_{i=1}^{m}\Theta'_{m+1}(S_i(\omega))
    +\sum_{k=1}^{n}\Theta'_{m+1}(S_{\bar k}(\omega))\\
  &\qquad
    -\Theta'_{m+1}(\omega)\wedge\Theta'_{m+1}(Q_{m,n}).
\end{align*}
By $(1)$--$(3)$ of Lemma~\ref{lem:bunretsutoTheta}, this becomes
\begin{align*}
  \Theta'_{m+1}(d'(\omega))
  &=D'(\Theta'_m(\omega))
    +\Theta'_{m+1}(S_{\bar1}(\omega))
    -S_{\bar1}(\Theta'_m(\omega))\\
  &\qquad
    -\Theta'_{m+1}(\omega)\wedge\Theta'_{m+1}(Q_{m,n})\\
  &=D'(\Theta'_m(\omega))
    -\Theta'_m(\omega)\wedge Q_{m,n}
    -S_{\bar1}(\Theta'_m(\omega))\\
  &\qquad
    -\Theta'_{m+1}(\omega)\wedge\Theta'_{m+1}(Q_{m,n})\\
  &=d'(\Theta'_m(\omega))
    -S_{\bar1}(\Theta'_m(\omega))
    -\Theta'_{m+1}(\omega)\wedge\Theta'_{m+1}(Q_{m,n}).
\end{align*}
Since $\Theta'_{m+1}(e_{m+1,\bar1})=-Q_{m,n}$ and $(\Theta'_{m+1})^2=\text{id}$, we have
\[
  \Theta'_{m+1}(Q_{m,n})=-e_{m+1,\bar1}.
\]
Moreover, $(4)$ of Lemma~\ref{lem:bunretsutoTheta} gives
\begin{align*}
  S_{\bar1}(\Theta'_m(\omega))
  &=s_{\bar1}(\Theta'_m(\omega))\wedge e_{m+1,\bar1}\\
  &=\Theta'_{m+1}(\omega)\wedge e_{m+1,\bar1}.
\end{align*}
The last two terms in the preceding expression therefore cancel, yielding
\[
  \Theta'_{m+1}(d'(\omega))=d'(\Theta'_m(\omega)).
\]
\end{proof}

Thus, $\Theta$ defines an involution on the chain complex $(\ICG(n),d)$.
Moreover, the following holds.

\begin{lem}\label{lem:grdenoThetatotheta}
\emph{Let $q\in\ZZ$ and $p\ge0$. We denote the involution induced by $\Theta$ on }$\gr_p\ICG^{q}(n)$ \emph{by}
\[
  \overline\Theta:\gr_p\ICG^{q}(n)\to\gr_p\ICG^{q}(n).
\]
\emph{Then $\overline\Theta=\theta$.}
\end{lem}
\begin{proof}
For an internally connected graph $\Gamma\in\ICG(n)$, it suffices to show that retaining only the terms in $\Theta(\Gamma)$ in which the internal loop number has not increased yields $\theta(\Gamma)$.
The assertion is immediate if $\Gamma$ has no internal vertices or if $N(x_1)=\emptyset$.
We may therefore assume that $\Gamma$ has at least one internal vertex and that $N(x_1)\ne\emptyset$.

Let $\Gamma_{u}$ be an internally connected graph obtained by reattaching the endpoint at $x_1$ of an edge $\{u,x_1\}\in N(x_1)$ to an internal vertex.
By Remark~\ref{loopnumberofint}, we have $l(\Gamma_{u})=l(\Gamma)+1$.
More generally, when the endpoints at $x_1$ of edges in $N(x_1)$ are reattached to vertices of $\Gamma$, the internal loop number strictly increases whenever at least one such endpoint is reattached to an internal vertex.
Thus, $\overline\Theta$ is obtained by reattaching these endpoints only to external vertices, summing over all choices that produce neither self-loops nor double edges, and multiplying the result by $(-1)^{\#N(x_1)}$.
This is precisely the definition of $\theta$.
\end{proof}
We now prove Theorem~\ref{thm:main}$(1)$.
\begin{proof}[Proof of Theorem~\ref{thm:main}(1)]
Let $\varphi([X_0])\in\krvnk$.
By the definition of $\krvnk$, there exists $X\in \ICG(n)$ such that $X\equiv X_0\mod F_{1}$, $|X|=0$, and $dX\equiv 0\mod F_{k+1}$.
Consider $\Theta(X)\in\ICG(n)$.
By Lemma~\ref{lem:grdenoThetatotheta}, we have $\Theta(X)\equiv \theta(X_0)\mod F_{1}$.
Since $\Theta$ preserves degree, we also have $|\Theta(X)|=|X|=0$.
Moreover, Proposition~\ref{prop:dtoThetanokakansei} and the fact that $\Theta$ preserves the filtration imply
$d(\Theta(X))=\Theta(d(X))\equiv 0\mod{ F_{k+1}}$.
Thus, by Proposition~\ref{compatibilityoftheta}, $\theta(\varphi([X_0]))=\varphi([\theta(X_0)])\in\krvnk$.
\end{proof}

Theorem~\ref{thm:main}(1) yields the following corollary.
\begin{cor}\label{cor:krvnknoS_n+1sayou}
\emph{The Lie subalgebra $({\krv_{n}}^{k})^{\geq2}$ of $\krvnk$ consisting of elements of weight at least $2$ is stable under the $\mathfrak{S}_{n+1}$-action on $\sder_n^{\geq2}$.}
\end{cor}
\begin{proof}
By Proposition~\ref{proposition:S_n-act on krvk and krvt}, $\krvnk$ carries an $\mathfrak{S}_n$-action.
Moreover, the $\mathfrak{S}_{n+1}$-action on $\sder_n^{\ge2}$ is determined by the $\mathfrak{S}_n$-action and $\theta$.
Since $\krvnk$ is stable under $\theta$ by Theorem~\ref{thm:main}(1), restricting the $\mathfrak{S}_{n+1}$-action on $\sder_n^{\ge2}$ to $({\krv_{n}}^{k})^{\geq2}$ gives a natural $\mathfrak{S}_{n+1}$-action on this subspace.
\end{proof}
In this section, we prove Theorem~\ref{thm:main}(2).
To distinguish the involutions $\Theta$, we denote those on $\ICG(1)$ and $\ICG(2)$ by $\Theta_1$ and $\Theta_2$, respectively.

\begin{lem}\label{lem:Thetatodeltanokankei}
\emph{The involutions $\Theta_1$, $\Theta_2$ and the map $\delta:\ICG(1)\to\ICG(2)$ satisfy
\[
   \Theta_{2}\delta+\delta\Theta_1=\delta_{0}(\text{id}+\Theta_{1}).
\]
}
\end{lem}
\begin{proof}
As before, we work in the exterior algebras and use Lemma~\ref{lem:gaisekidaisuutonodoukei}.
By Remark~\ref{naibuchoutennganain-graph}, an internally connected graph without internal vertices consists of a single edge joining two distinct external vertices, together with any isolated external vertices. Thus $\ICG(1)=\ICG(1)_{\mathrm{int}}$, and it suffices to fix $m\ge1$.
In this proof, $\Theta'_1$ and $\Theta'_2$ denote the involutions on $\bigwedge V_{m,1}$ and $\bigwedge V_{m,2}$, respectively; thus, their subscripts indicate the number of external vertices.

For $l=0,1,2$, define a $\KK$-algebra homomorphism
$\delta'_l:\bigwedge V_{m,1}\to\bigwedge V_{m,2}$ as follows.
For $1\le i\le m$, set
\[
  \delta'_0(e_{i,\bar1}):=e_{i,\bar2},\qquad
  \delta'_1(e_{i,\bar1}):=e_{i,\bar1}+e_{i,\bar2},\qquad
  \delta'_2(e_{i,\bar1}):=e_{i,\bar1}.
\]
For every remaining generator $e_{i,j}$, set $\delta'_l(e_{i,j})=e_{i,j}$ for all $l=0,1,2$.
These maps commute with the $\mathfrak{S}_{m}$-action and therefore induce linear maps $\widetilde\delta_l$ from $\Lambda_{m,1}$ to $\Lambda_{m,2}$.
Set
\[
  \widehat\delta_l:=\psi^{-1}\circ\widetilde\delta_l\circ\psi.
\]
On the component with $m$ internal vertices, the coface map is therefore
\[
  \delta_l=\pi_C\circ\widehat\delta_l\circ i_C,
  \qquad i_C:\ICG(1)\hookrightarrow\hatgra(1),\quad
  \pi_C:\hatgra(2)\to\ICG(2).
\]
For $n=1,2$, let $W_n$ be the kernel of $\pi_t:\hatIt(n)\to\ICG(n)_{\mathrm{int}}$.
The coface formulas preserve internal connectedness and internal valences, so $\widehat\delta_l$ maps $\hatIt(1)$ into $\hatIt(2)$ on the component under consideration.
Moreover, $\widehat\delta_l(W_1)\subseteq W_2$ on this component: the external vertex of every graph spanning $W_1$ is isolated, so both external vertices remain isolated in its image.
Since $\wT$ preserves $W_n$ by Lemma~\ref{lemma:hojonokuukantobibunnnocompatibility}, the coface maps and involutions descend to the quotients $\hatIt(n)/W_n\cong\ICG(n)_{\mathrm{int}}$, where they induce $\delta_l$ and $\Theta_n$, respectively.
Thus, setting $\delta':=\delta'_0-\delta'_1+\delta'_2$, it suffices to prove
\[
   \Theta'_2\delta'+\delta'\Theta'_1
   =\delta'_0(\text{id}+\Theta'_1).
\]
Direct calculation on the generators gives
\[
  \Theta'_2\delta'_0=\delta'_0,\qquad
  \Theta'_2\delta'_2=\delta'_1\Theta'_1,\qquad
  \Theta'_2\delta'_1=\delta'_2\Theta'_1.
\]
Consequently,
\begin{align*}
  \Theta'_2\delta'+\delta'\Theta'_1
  &=\Theta'_2\delta'_0+\delta'_0\Theta'_1\\
  &=\delta'_0+\delta'_0\Theta'_1\\
  &=\delta'_0(\text{id}+\Theta'_1).
\end{align*}
\end{proof}

By Lemma~\ref{lem:Thetatodeltanokankei}, every $Y\in\ICG(1)$ satisfying $\Theta_1(Y)=-Y$ satisfies
\[
  \Theta_2(\delta(Y))=-\delta(\Theta_1(Y)).
\]
Define a linear map $\pi_x:\ICG(2)\to\ICG(1)$ as follows.
For a graph $\Gamma\in\ICG(2)$ with $N(x)\ne\emptyset$, set $\pi_x(\Gamma)=0$.
If $N(x)=\emptyset$, let $\pi_x(\Gamma)$ be the $1$-graph obtained by deleting the external vertex $x$ and relabeling the remaining external vertex as $x_1$.
Then $\pi_x$ is a chain map.
The following also holds.
\begin{lem}\label{piTheta}
\emph{We have
\[
  \pi_x\Theta_2\delta=\text{id}+\Theta_1.
\]
}
\end{lem}
\begin{proof}
By definition, $\pi_x\delta_0=\text{id}$.
Moreover, in $\delta=\delta_0-\delta_1+\delta_2$, the terms having no edge incident to $x$ cancel, so $\pi_x\delta=0$.
Applying $\pi_x$ to both sides of the identity in Lemma~\ref{lem:Thetatodeltanokankei} therefore gives
\[
  \pi_x\Theta_2\delta=\text{id}+\Theta_1.
\]
\end{proof}

We now prove Theorem~\ref{thm:main}(2).
\begin{proof}[Proof of Theorem~\ref{thm:main}(2)]
Let $\varphi([X_0])\in\krvtk$.
By the definition of $\krvtk$, there exists $(X,Y)\in\ICG(2)\times\ICG(1)$ satisfying
$X\equiv X_0\mod F_1$, $|X|=0$, and $dX\equiv\delta Y\mod F_{k+1}$.
Set $H:=\pi_x\Theta_2$, and $E:=dX-\delta Y\in F_{k+1}$.
Define
\[
  X^-:=X-\frac{1}{2}\delta H(X),\qquad
  Y^-:=\frac{1}{2}(Y-\Theta_1Y).
\]
Since $H$ and $\delta$ are chain maps, we have
\begin{align*}
  dX^--\delta Y^-
  &=dX-\frac{1}{2}d\delta H(X)
    -\frac{1}{2}(\delta Y-\delta\Theta_1Y)\\
  &=dX-\frac{1}{2}\delta H(dX)
    -\frac{1}{2}(\delta Y-\delta\Theta_1Y)\\
  &=dX-\frac{1}{2}\delta H(E+\delta Y)
    -\frac{1}{2}(\delta Y-\delta\Theta_1Y).
\end{align*}
By Lemma~\ref{piTheta}, we have $H\delta=\text{id}+\Theta_1$, and hence
\[
  \delta H(E+\delta Y)+\delta Y-\delta\Theta_1Y
  =\delta H(E)+2\delta Y.
\]
Since $H$ and $\delta$ preserve the filtration, it follows that
\begin{equation}\label{eq:dX-deltaY}
  dX^--\delta Y^-
  =E-\frac{1}{2}\delta H(E)\in F_{k+1}.
\end{equation}

Since $|X|=0$ and $H$ preserves degree, we have $H(X)\in\ICG^0(1)$.
There are no internally connected graphs with one external vertex, internal loop number $0$, and degree $0$.
Indeed, if such a graph has internal vertices, its interior is a trivalent tree.
A trivalent tree with at least one trivalent vertex has a trivalent vertex adjacent to at least two leaves.
Since all leaves carry the same external label, the corresponding graph would have a double edge.
If there are no internal vertices, the graph would have to be a single edge joining two distinct external vertices, which is impossible for a $1$-graph.
Thus, $H(X)\equiv0\mod F_1(1)$, and consequently
\[
  X^-\equiv X_0\mod F_1(2).
\]

Consider the pair
\[
  (\Theta_2(X^-),-\Theta_1(Y^-))
  \in\ICG(2)\times\ICG(1).
\]
By Lemma~\ref{lem:grdenoThetatotheta}, we have
\[
  \Theta_2(X^-)\equiv\theta(X_0)\mod F_1.
\]
Moreover, $|\Theta_2(X^-)|=0$, since $\Theta_2$ preserves degree.

The identity $\Theta_1^2=\text{id}$ implies $\Theta_1(Y^-)=-Y^-$.
Thus, Lemma~\ref{lem:Thetatodeltanokankei} gives
\[
  \Theta_2\delta Y^-=-\delta\Theta_1Y^-.
\]
Applying $\Theta_2$ to~(\ref{eq:dX-deltaY}) and using its compatibility with $d$ and the filtration, we obtain
\[
  d\Theta_2X^-
  =\Theta_2dX^-
  \equiv\Theta_2\delta Y^-
  =-\delta\Theta_1Y^-
  =\delta(-\Theta_1Y^-)
  \mod F_{k+1}.
\]
It follows from Proposition~\ref{compatibilityoftheta} that $\theta(\varphi([X_0]))=\varphi([\theta(X_0)])\in\krvtk$.
\end{proof}

As in Corollary~\ref{cor:krvnknoS_n+1sayou}, we obtain the following from Theorem~\ref{thm:main}(2).

\begin{cor}\label{cor:krvtknoS_3sayou}
\emph{The Lie subalgebra $({\widehat{\krv}_{2}}^{k})^{\geq2}$ of $\krvtk$ consisting of elements of weight at least $2$ is stable under the $S_3$-action on $\sder_2^{\geq2}$.}
\end{cor}
\appendix
\section{The spectral sequence and special derivations}\label{appendix:The spectral sequence and special derivations}
  In this appendix, we give more detailed definitions of the isomorphism~(\ref{equation:varphi}) and the embedding~(\ref{equation:iota}) reviewed in Section~\ref{section:graph cpx}.
 
First, we discuss $E^{p,q}_{1}(n)$.
To this end, we first recall the relation between the internal loop number and the degree.
For an internally connected graph $\Gamma$, define
\[
 \epsilon(\Gamma):=\sum_{u\in V_{\text{int}}}(\val(u)-3)
\]
and set this quantity to $0$ if $\Gamma$ has no internal vertices.
The following holds.
\begin{lem}\label{kasuutolooptodeg}
\emph{For every internally connected admissible graph $\Gamma$, we have
    \[
    \epsilon(\Gamma)=l(\Gamma)-|\Gamma|.
\]
    Moreover, $\epsilon(\Gamma)\ge 0$.}
\end{lem}
\begin{proof}
If $\Gamma$ has no internal vertices, Remark~\ref{naibuchoutennganain-graph} gives $l(\Gamma)=0$.
Since $|\Gamma|=0$ and $\epsilon(\Gamma)=0$, we obtain $\epsilon(\Gamma)=l(\Gamma)-|\Gamma|=0\ge0$.

Suppose now that $\Gamma$ has at least one internal vertex.
Let $E_{\text{ext}}$ be the set of edges having an external vertex as an endpoint.
Since $\Gamma$ has at least one internal vertex, Remark~\ref{naibuchoutennganain-graph} implies that there are no edges joining two external vertices.
Thus, in the sum of the valences of the internal vertices, each edge joining two internal vertices is counted twice, whereas each edge having an external endpoint is counted once. 
Hence
\[
 \sum_{u\in V_{\text{int}} }\val(u)=2\#E_{\text{int}}+\#E_{\text{ext}}.
\]
It follows that
\begin{align*}
    \epsilon(\Gamma)=2\#E_{\text{int}}+\#E_{\text{ext}}-3\#V_{\text{int}}=l(\Gamma)-|\Gamma|.
\end{align*}

Finally, the trivalence condition on $\Gamma$ implies $\epsilon(\Gamma)\ge0$.
\end{proof}
 Let $(p,q)\in\ZZ^2$.
By Lemma~\ref{kasuutolooptodeg}, every graph $\Gamma\in\gr_{p}\ICG^{p+q}(n)$ satisfies
\[
  \epsilon(\Gamma)=l(\Gamma)-|\Gamma|=p-(p+q)=-q\ge0.
\]
In particular, $\gr_{p}\ICG^{p+q}(n)=0$ for $q>0$.
For $q=0,-1$, we obtain the following.
\begin{lem}\label{lemma:gr_p^pnokuukan}
\emph{Let $p\in\ZZ_{\ge0}$, and let $\Gamma$ be an internally connected admissible graph.
If $l(\Gamma)=|\Gamma|=p$, then every internal vertex of $\Gamma$ has valence $3$.
If $l(\Gamma)=p$ and $|\Gamma|=p-1$, then exactly one internal vertex has valence $4$, and all other internal vertices have valence $3$.
Moreover, $d_0(\gr_{p}\ICG^{p}(n))=0$.}
\end{lem}
\begin{proof}
By Lemma~\ref{kasuutolooptodeg}, if $l(\Gamma)=|\Gamma|$, then $\epsilon(\Gamma)=0$.
The trivalence condition on $\Gamma$ therefore implies that every internal vertex is trivalent.
Similarly, if $l(\Gamma)-|\Gamma|=1$, then $\epsilon(\Gamma)=1$, so exactly one internal vertex has valence $4$, and all other internal vertices are trivalent.

Splitting an internal vertex does not increase the internal loop number.
By contrast, internal connectedness implies that splitting an external vertex increases the internal loop number by at least $1$.
Thus, $d_0$ consists of internal vertex splittings.
Splitting a trivalent internal vertex necessarily produces a vertex of valence at most two, so the resulting term vanishes in $\ICG(n)$ or $\hattriv(n)$.
Hence $d_0(\gr_{p}\ICG^{p}(n))=0$.
\end{proof}
We now describe how to associate a Lie monomial $L(T,r;\varepsilon)$ in the completed free Lie algebra $\lie_n$ to an ordered rooted trivalent tree $(T,r,\varepsilon)$ whose leaves are labeled by $x_1,\dots,x_n$.
Let $k$ be the number of trivalent vertices of $T$.
The construction is inductive on $k$.
Throughout the following discussion, for an ordered graph $(\Gamma,\varepsilon)$, let $e_i\in E$ denote the unique edge satisfying $\varepsilon(e_i)=i$.

Write $T=(V,E)$.
First, if $k=0$, then $T$ consists of a single edge joining the root to its unique leaf.
If the endpoint opposite the root $r$ is labeled $x_i$, set
$L(T,r;\varepsilon):=x_i$.

Suppose that $k\geq 1$.
Let $e\in E$ be the edge incident to the root $r\in V$, and let $v\in V$ be its other endpoint.
Denote the two edges incident to $v$ other than $e$ by $e_i\,,e_j\in E\,(i<j)$.
Remove the root $r$ and the edge $e$, and split $v$ into two univalent vertices $r_i,r_j$, attaching $e_i$ to $r_i$ and $e_j$ to $r_j$.
Regard the two resulting trees as rooted trees $T_i,T_j$ with roots $r_i,r_j$, respectively.
Each tree inherits the original leaf labels.

Let $E_i,E_j$ be the edge sets of $T_i,T_j$, respectively.
Let $\varepsilon_i,\varepsilon_j$ be the edge orderings induced by restricting $\varepsilon$ to $E_i,E_j$, respectively.
Identify $\varepsilon$ with the sequence of edges in increasing order, and denote the sign of the permutation that rearranges this sequence into $(e,\varepsilon_i,\varepsilon_j)$ by
\[
  \sigma
  :=\sgn\bigl(\varepsilon\longrightarrow(e,\varepsilon_i,\varepsilon_j)\bigr).
\]
Thus, the edges are rearranged so that the root edge $e$ comes first, followed by all edges of the branch $T_i$ and then all edges of the branch $T_j$, while preserving the order within each branch.
Define
\begin{equation}\label{eq:rooted-tree-lie-word}
  L(T,r;\varepsilon)
  :=\sigma\,
  \bigl[L(T_i,r_i;\varepsilon_i),\,L(T_j,r_j;\varepsilon_j)\bigr].
\end{equation}

Since the total number of trivalent vertices in $T_i,T_j$ is $k-1$, each term on the right-hand side is defined inductively.
\begin{ex}\label{netusisankakitolieword}
 Let $(T,r,\varepsilon)$ be the following rooted trivalent tree, where $x=x_1$ and $y=x_2$:
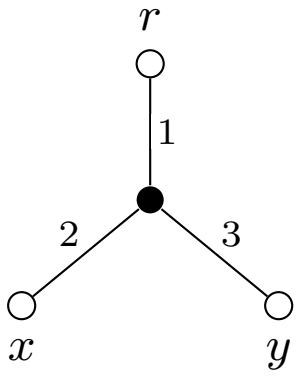
\[
  (T,r,\varepsilon)=
\begin{tikzpicture}[baseline=(current bounding box.center),scale=1,
  every node/.style={font=\small},
  ext/.style={circle,draw,fill=white,inner sep=1.8pt},
  int/.style={circle,fill=black,inner sep=1.8pt}]
  \node[int] (v) at (0,0) {};
  \node[ext,label=above:{$r$}] (r) at (0,0.9) {};
  \node[ext,label=below:{$x$}] (x) at (-0.85,-0.7) {};
  \node[ext,label=below:{$y$}] (y) at (0.85,-0.7) {};
  \draw (r) -- node[midway,right,fill=white,inner sep=1pt] {\scriptsize $1$} (v);
  \draw (v) -- node[midway,above left,fill=white,inner sep=1pt] {\scriptsize $2$} (x);
  \draw (v) -- node[midway,above right,fill=white,inner sep=1pt] {\scriptsize $3$} (y);
\end{tikzpicture}.
\]
The root edge comes first, followed by the edge ending at $x$ and then the edge ending at $y$.
Thus, the permutation in the recursive definition has sign $+1$, and
\[
  L(T,r;\varepsilon)=[x,y].
\]
If $\varepsilon'$ is obtained by exchanging the second and third edges, then
\[
  L(T,r;\varepsilon')=[y,x]=-[x,y].
\]
This illustrates the dependence on the edge ordering.
\end{ex}

We return to internally connected graphs.
Lemma~\ref{lemma:gr_p^pnokuukan} gives
$$E^{p,0}_{1}(n)=\gr_{p}\ICG^p(n)/d_0(\gr_p\ICG^{p-1}(n)).$$
For $p=0$, the interior $\Gamma_{\text{int}}$ of a graph $\Gamma\in\gr_{0}\ICG^{0}(n)$ is a trivalent tree.
Each univalent vertex of $\Gamma_{\text{int}}$ arises from an external vertex and therefore inherits a label from $x_1,\dots,x_n$.
We often denote a leaf of $\Gamma_{\text{int}}$ labeled $x_i$, together with its label, by $r_i$.
Choose one such univalent vertex $r_i$ and take it as the root.
Denote the resulting rooted trivalent tree by $(\Gamma_{\text{int}},r_i)$.
The edge ordering $\varepsilon$ of $\Gamma$ induces an edge ordering on $(\Gamma_{\text{int}},r_i)$.
Define
\[
\Gamma_i(x_1,\dots,x_n):=\sum_{r_i}L(\Gamma_{\text{int}},r_i,\varepsilon)\in\lie_n,
\]
where the sum runs over all univalent vertices of $\Gamma_{\text{int}}$ labeled $x_i$.
Set
\[
\varphi({\Gamma}):=(\Gamma_{1},\dots,\Gamma_{n})\in\tder_n.
\]
Extending linearly defines a linear map $\varphi:\,\gr_0\ICG^0(n)\to\tder_n$.
The following proposition holds.
\begin{prop}[{\cite[Lemma~4]{sw}}]\label{sdernnodoukei}
\emph{The image of $\varphi$ is $\sder_n$.
Moreover, $\varphi$ induces an isomorphism of vector spaces completed with respect to weight:
\[
E^{0,0}_{1}(n)=H^{0}(\gr_{0}\ICG(n),d_0)\cong\sder_n.
\]
}
\end{prop}
\begin{rem}
  In \cite{sw}, $\ICG(n)$ is equipped with a $\li$-algebra structure, which induces a Lie algebra structure on $E^{0,0}_{1}(n)$.
  It is also stated there that the isomorphism in Proposition~\ref{sdernnodoukei} is an isomorphism of Lie algebras.
  Since the induced Lie algebra structure on $E^{0,0}_{1}(n)$ is not used in this paper, we do not discuss it here.
  For a detailed account, see \cite{Fe}.
  The isomorphism in this proposition was also established, in essence, in \cite{VD} using a different formulation.
\end{rem}
We next describe the relation between $E^{1,0}_{1}(n)$ and the space of cyclic words $\tra_n$.
By Lemma~\ref{lemma:gr_p^pnokuukan}, every internal vertex of an internally connected graph $\Gamma\in\gr_{1}\ICG^{1}(n)$ with internal loop number $1$ and degree $1$ is trivalent.
As in the case of $E^{0,0}_{1}(n)$, the univalent vertices of $\Gamma_{\text{int}}$ inherit labels from $x_1,\dots,x_n$ corresponding to the original external vertices.
Moreover, $\Gamma_{\text{int}}$ has a unique cycle.

For a graph $\Gamma$ whose internal vertices all lie on the cycle, we associate a cyclic word as follows.
Choose a starting vertex and an orientation of the cycle, and enumerate the internal vertices in the resulting order as $v_1,\ldots,v_m$.
Set $v_{m+1}=v_1$, and denote the edge joining $v_i$ to $v_{i+1}$ by $c_i$.
Since $v_i$ is trivalent, it is incident to exactly one edge $\ell_i$ other than $c_i,c_{i-1}$.
Let $x_{j_i}$ be the label of the external endpoint of $\ell_i$.
Let $\omega$ be the given edge ordering, and set
\[
  \eta=(c_1,\ldots,c_m,\ell_1,\ldots,\ell_m),\qquad
  \varepsilon=\sgn(\omega\longrightarrow\eta).
\]
Here, $\varepsilon$ is the sign of the permutation that rearranges $\omega$ into $\eta$.
Set
\[
  w=x_{j_1}\cdots x_{j_m},\qquad
  w^{\mathrm{rev}}=x_{j_m}\cdots x_{j_1}
\]
and define the corresponding cyclic word by
\begin{equation}\label{eq:one-loop-cyclic-word}
  \iota([\Gamma])
  =
  (-1)^{\binom{m-1}{2}}\varepsilon\bigl(
    \operatorname{tr}(w)-(-1)^m\operatorname{tr}(w^{\mathrm{rev}})
  \bigr).
\end{equation}

Here, $\operatorname{tr}$ is the projection sending a noncommutative word to its cyclic class.
The factor $(-1)^{\binom{m-1}{2}}$ accounts for the edge ordering in~\eqref{eq:rooted-tree-lie-word} and the convention that vertex splitting places the new edge last.

\begin{rem}
  This expression is independent of the choice of starting vertex and orientation.
  Indeed, moving the starting vertex forward by one cyclically permutes both the sequence of cycle edges and the sequence of legs, so the resulting permutation of all edges has sign $+1$.
  Reversing the orientation while fixing the starting vertex $v_1$ reverses the entire sequence of cycle edges and reverses the sequence of legs other than $\ell_1$.
  Thus, $\varepsilon$ is multiplied by
\[
  (-1)^{\binom{m}{2}+\binom{m-1}{2}}=(-1)^{m-1}.
\]
  On the other hand, $w$ and $w^{\mathrm{rev}}$ are interchanged as cyclic words, so the expression in parentheses in~\eqref{eq:one-loop-cyclic-word} is multiplied by the same sign.
  Hence their product is unchanged.
\end{rem}
\begin{ex}
  Let $x=x_1$, $y=x_2$, and $z=x_3$, and consider the following internally connected $3$-graph:
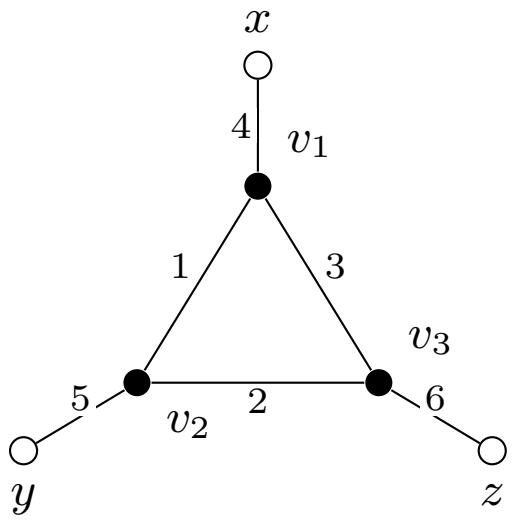
\[
  \Gamma=
\begin{tikzpicture}[baseline=(current bounding box.center),scale=1,
  every node/.style={font=\small},
  ext/.style={circle,draw,fill=white,inner sep=1.8pt},
  int/.style={circle,fill=black,inner sep=1.8pt}]
  \node[int,label=above right:{$v_1$}] (a) at (0,0.85) {};
  \node[int,label=below right:{$v_2$}] (b) at (-0.8,-0.45) {};
  \node[int,label=above right:{$v_3$}] (c) at (0.8,-0.45) {};
  \node[ext,label=above:{$x$}] (x) at (0,1.65) {};
  \node[ext,label=below:{$y$}] (y) at (-1.55,-0.9) {};
  \node[ext,label=below:{$z$}] (z) at (1.55,-0.9) {};
  \draw (a) -- node[midway,above left,fill=white,inner sep=1pt] {\scriptsize $1$} (b);
  \draw (b) -- node[midway,below,fill=white,inner sep=1pt] {\scriptsize $2$} (c);
  \draw (c) -- node[midway,above right,fill=white,inner sep=1pt] {\scriptsize $3$} (a);
  \draw (a) -- node[midway,left,fill=white,inner sep=1pt] {\scriptsize $4$} (x);
  \draw (b) -- node[midway,above,fill=white,inner sep=1pt] {\scriptsize $5$} (y);
  \draw (c) -- node[midway,above,fill=white,inner sep=1pt] {\scriptsize $6$} (z);
\end{tikzpicture}.
\]
Traverse the cycle in the order $v_1,v_2,v_3$.
The cycle edges are numbered $1,2,3$, and the corresponding legs are numbered $4,5,6$.
Thus, the given edge ordering is already $(c_1,c_2,c_3,\ell_1,\ell_2,\ell_3)$, so the permutation sign is $+1$.
Since the cycle has length $3$, the factor $(-1)^{\binom{m-1}{2}}$ is $-1$. Hence
\[
  \iota([\Gamma])
  =-\bigl(\operatorname{tr}(xyz)+\operatorname{tr}(zyx)\bigr).
  \]
\end{ex}

For a general $\Gamma\in\gr_{1}\ICG^{1}(n)$, the following lemma reduces the construction to the case in which all internal vertices lie on the cycle.
\begin{lem}[\cite{sw}]\label{1loopIHX}
\emph{For every $\Gamma\in\gr_{1}\ICG^{1}(n)$, there exists a unique linear combination $\Gamma'\in\gr_{1}\ICG^{1}(n)$ of graphs whose internal vertices all lie on the cycle such that
  \[
    \Gamma-\Gamma'\in d_0\bigl(\gr_{1}\ICG^{0}(n)\bigr).
  \]
  }
\end{lem}
For a proof, see \cite{sw}.
This yields an embedding
\[
\iota:E^{1,0}_{1}(n)=H^{1}(\gr_{1}\ICG(n),d_0)\hookrightarrow\tra_{n}.
\]

\bigskip
{\bf Acknowledgements.}
The author would like to express sincere gratitude to Professor Hidekazu Furusho for his valuable comments and helpful suggestions in the preparation of this paper.

\medskip
{\bf Declaration of Generative AI Use.}
ChatGPT-6-Astra (OpenAI), a generative AI tool, was used during the
preparation of this manuscript to assist with the exploration and
exposition of selected mathematical arguments.
In particular, the involution $\Theta$ defined in
Section~\ref{section:mainthm1noshoumei} was developed through
discussions with this tool.
The tool was also used to assist in constructing illustrative examples,
creating figures, and translating the text.
All mathematical statements, calculations, and proofs
included in the final manuscript were critically reviewed and
independently verified by the author, who takes full responsibility
for its content.

\end{document}